\documentclass[11pt,reqno]{amsart}
\usepackage[T1]{fontenc}
\usepackage[nomath]{lmodern}
\usepackage{amsmath,amssymb,amscd,mathtools}
\usepackage{microtype}
\microtypesetup{expansion=false}
\usepackage{needspace}
\usepackage{enumitem}
\usepackage{array}
\usepackage{xcolor}
\usepackage[colorlinks=true,linkcolor=blue!55!black,citecolor=blue!55!black,
  urlcolor=blue!55!black]{hyperref}
\hypersetup{
  pdftitle={Minimum finite covers killing the degree-three cohomology of elementary abelian groups},
  pdfsubject={Least kernel orders of finite extensions killing ordinary degree-three cohomology of elementary abelian groups},
  pdfkeywords={group cohomology, inflation, finite extension, Frattini extension, elementary abelian group, p-covering group, Schur cover, exterior algebra, anomaly resolution}
}
\hypersetup{pdfauthor={BaiXun Deng}}

\numberwithin{equation}{section}

\newtheorem{theorem}[equation]{Theorem}
\newtheorem{proposition}[equation]{Proposition}
\newtheorem{lemma}[equation]{Lemma}
\newtheorem{corollary}[equation]{Corollary}
\theoremstyle{definition}

\newtheorem{example}[equation]{Example}
\theoremstyle{remark}
\newtheorem{remark}[equation]{Remark}

\newcommand{\T}{\mathbb T}

\newcommand{\Z}{\mathbb Z}
\newcommand{\F}{\mathbb F}
\newcommand{\Sym}{\operatorname{Sym}}
\newcommand{\im}{\operatorname{im}}
\newcommand{\res}{\operatorname{res}}
\newcommand{\Aut}{\operatorname{Aut}}
\newcommand{\Hom}{\operatorname{Hom}}
\newcommand{\Ann}{\operatorname{Ann}}
\newcommand{\rank}{\operatorname{rank}}
\newcommand{\crk}{\operatorname{crk}}
\newcommand{\gauss}[2]{\genfrac{[}{]}{0pt}{}{#1}{#2}}

\newcommand{\GL}{\operatorname{GL}}
\newcommand{\Sq}{\operatorname{Sq}}
\newcommand{\Dk}{\mathcal D}
\newcommand{\VecCat}{\operatorname{Vec}}
\newcommand{\efin}{e_{\mathrm{fin}}}
\newcommand{\eab}{e_{\mathrm{ab}}}
\newcommand{\ecent}{e_{\mathrm{cent}}}
\newcommand{\eea}{e_{\mathrm{cEA}}}
\title[Minimum covers killing degree-three cohomology]
{Minimum finite covers killing the degree-three cohomology of elementary
abelian groups}
\author{BaiXun Deng}
\address{Independent researcher}
\email{Riemann\_rein@outlook.com}
\begin{document}
\raggedbottom
\emergencystretch=3em
\begin{abstract}
We determine the least kernel order of a finite cover killing all of
\(H^3(C_p^r,\mathbb{R}/\mathbb{Z})\). For every prime \(p\) and every
\(r\ge1\) this order is \(p^{m_r}\), where
\(m_r=\lceil(r^2+5)/6\rceil\), and it is the same for arbitrary, abelian
and central kernels. Every minimum has central elementary
abelian Frattini kernel. Over a fixed base, the minima are parametrized
by the \(m_r\)-dimensional subspaces of \(H^2(C_p^r,\mathbb{F}_p)\) whose cup
products with \(H^1(C_p^r,\mathbb{F}_p)\) span \(H^3(C_p^r,\mathbb R/\mathbb Z)\)
after applying the coefficient inclusion \(\mathbb F_p\hookrightarrow\mathbb R/\mathbb Z\).
Quotienting a minimum by any subgroup of its kernel gives a minimum for
its own inflation kernel. For odd \(p\), the cubic summand
\(\Lambda^3H^1\) has cost \(p^{\lceil(r-1)(r-2)/6\rceil}\), except at
\(r=5\), where the cost is \(p^3\). For partial targets at odd primes, the
common restriction index can exceed the simultaneous cost. The
constructions use counts of dual cubic forms over the prime field and
explicit low-rank row spaces. The
lower bound comes from a capacity bound valid over every finite
\(p\)-group, and the rigidity of minima from the fact that every other
kind of kernel falls short of this bound by at least \(r\) dimensions.
\end{abstract}
\maketitle
\setcounter{tocdepth}{1}
\tableofcontents

\newtheorem{mainthm}{Theorem}
\renewcommand{\themainthm}{\Alph{mainthm}}

\section{Introduction}
\label{intro:section}

\subsection{The problem}

Let \(G\) be a finite group and \(U\le H^3(G,\T)\), where \(\T=\mathbb R/\Z\)
carries the trivial action. A surjection \(\pi:E\twoheadrightarrow G\) of finite groups
\emph{kills} \(U\) if inflation
\(\pi^*:H^3(G,\T)\to H^3(E,\T)\) vanishes on \(U\).
The \emph{cost} of \(U\) is the least kernel order of such a cover,
\[
 \efin(G,U)=\min\{|\ker\pi|:\pi:E\twoheadrightarrow G\text{ finite},\ \pi^*U=0\},
\]
and \(\eab\), \(\ecent\) and \(\eea\) denote the same minimum over abelian,
central, and central elementary abelian kernels, respectively. We assign
the value \(+\infty\) when the indicated family is empty. Thus
\(\efin\le\eab\le\ecent\le\eea\). All four are simultaneous costs: one cover
must kill every class of \(U\), although each representing cocycle may have
its own primitive on it.

Finite covers with abelian kernel exist for every target. Evans and Gannon
\cite[Proposition~3]{EvansGannonReconstruction} use the killing of degree-three
classes by finite extensions, crediting the degree-three case to Jones
\cite[Lemma~7.1.2]{JonesActions} and the general statement to Opolka. Opolka
proved that a finite extension with abelian kernel kills a whole group
\(H^q(G,\mathbb Q/\Z)\), \(q\ge2\), first for \(G\) of odd order when \(q\ge3\)
\cite{OpolkaExtensions1993} and then, by realizing \(G\) as a Galois group
over \(\mathbb C(t)\), for every finite \(G\) \cite{OpolkaExtensionsII1994}; see
also \cite[Corollary~2.4 and Propositions~2.6 and~5.3]{OpolkaLifting}. He also
introduced an abelian
lifting index of a class or subgroup relative to a profinite group
\cite[Definitions~2.1 and~5.1]{OpolkaLifting}; for
\(U\le H^q(G,\mathbb Q/\Z)\), and relative to a profinite group of
cohomological dimension one, he shows that this index divides
\(|U|^{|G|^{q-2}}\) \cite[Proposition~5.3]{OpolkaLifting}, which for
\(U=H^3(C_p^r,\T)\) is \(p^{b_rp^r}\), with \(b_r\) as below. Décoppet
extended the killing lemma to twisted torsion coefficients by a
free-presentation argument \cite[Lemma~4.2.3]{DecoppetDrinfeld}, and
DeLazzer Meunier gives an expository proof for arbitrary coefficients, with
an abelian kernel of rank \((|G|-1)^2\) \cite{DeLazzerMeunier}.

In mathematical physics, killing a class of \(H^3(G,\T)\) by an extension is the
symmetry-extension mechanism for 't~Hooft anomalies of Wang, Wen and Witten
\cite[\S5.1]{WangWenWitten}. Tachikawa's construction uses a finite abelian
kernel of order \(|\Omega|^{(|G|-1)^2}\), on which \(G\) acts in general
nontrivially; here \(\Omega\le\T\) is the subgroup generated by the values of
a normalized representing cocycle with values in \(\mathbb Q/\Z\)
\cite[\S2.7]{Tachikawa}, see also \cite[\S4]{RobbinsSharpeVandermeulen}.
Vandermeulen asks, for a given class, for the least order of a finite
abelian kernel \(K\) in the formulation where the anomaly is resolved by a
class \(\mathfrak c\in H^2(G,K)\) and a class \(B\) with values in the dual
of \(K\) whose cup product with \(\mathfrak c\) is the anomaly
\cite[\S1.4 and footnote~5]{VandermeulenPerspectives}. Wang and You ask, in
every dimension, whether some extension \(\widetilde G\) of \(G\) trivializes
a given anomaly and, if so, what the minimal \(\widetilde G\) is
\cite[\S IV.D.2, issue~(1)]{WangYou}. The single-class question is the subject of the
companion paper \cite{SingleClassCost} (Section~\ref{intro:single}). Here the
target is the whole group \(H^3(C_p^r,\T)\).

\subsection{The degree-two benchmark}
\label{intro:schur}

In degree two we use the analogous definition of the cost.
For the whole of \(H^2(G,\T)\) the problem is Schur's. For a finite extension
\(1\to K\to E\to G\to1\), the five-term exact sequence with coefficients \(\T\)
\cite[Chapter~VII, \S6]{Brown} identifies the inflation kernel on
\(H^2(G,\T)\) with the image of the transgression
\(\Hom(K,\T)^E=\Hom(K/[K,E],\T)\to H^2(G,\T)\), whose kernel consists of the
restrictions of characters of \(E\). So a cover killing \(H^2(G,\T)\) has
\(|K|\ge|K/[K,E]|\ge|H^2(G,\T)|\), and equality holds exactly when \(K\) is
central, the transgression is injective, that is, \(K\le[E,E]\), and
\(|K|=|H^2(G,\T)|\). Hence \(\efin(G,H^2(G,\T))=|H^2(G,\T)|\) for every finite
group \(G\), and the minima are exactly the Schur covers (representation
groups) of \(G\): the central extensions with \(K\le Z(E)\cap[E,E]\) and
\(K\cong H_2(G,\Z)\). Opolka's killing theorem recovers Schur's representation
group in this degree \cite{OpolkaExtensions1993}.

\subsection{The whole target in degree three}

Let \(p\) be a prime, \(G=C_p^r\), \(k=\F_p\) and \(V=H^1(G,k)\). The group
\(H^3(G,\T)\) is elementary abelian of dimension \(b_r\), and we put
\[
 b_r=r+\binom r2+\binom r3=\frac{r(r^2+5)}6,\qquad
 m_r=\left\lceil\frac{b_r}{r}\right\rceil=\left\lceil\frac{r^2+5}6\right\rceil .
\]
For \(r=1,\dots,10\), \(m_r=1,2,3,4,5,7,9,12,15,18\). For odd \(p\),
\(H^3(G,\T)=\Sym^2V\oplus\Lambda^3V\) and
\(H^2(G,k)=\beta V\oplus\Lambda^2V\), with \(\beta\) the Bockstein; for
\(p=2\), \(H^3(G,\T)=P_3/\Sq^1P_2\) with \(P=k[x_1,\ldots,x_r]\)
(Lemmas~\ref{simact:elementary-ordinary-basis} and~\ref{two:target}).

\begin{mainthm}[The whole target]
\label{intro:A}
For every prime \(p\) and every \(r\ge1\),
\[
 \efin\bigl(C_p^r,H^3(C_p^r,\T)\bigr)=\eab=\ecent=\eea=p^{m_r}.
\]
Every finite cover \(\pi:E\twoheadrightarrow C_p^r\) killing
\(H^3(C_p^r,\T)\) with \(|\ker\pi|=p^{m_r}\) satisfies
\[
 \ker\pi=\Phi(E)\le Z(E),\qquad \ker\pi\cong C_p^{m_r},
\]
and \(E\) has class at most two and exponent \(p^2\). Up to isomorphism of
extensions over the identity of \(C_p^r\), these minima correspond bijectively
to the \(m_r\)-dimensional subspaces \(S\le H^2(C_p^r,k)\) for which the cup
product \(\mu_S:V\otimes S\to H^3(C_p^r,\T)\), \(u\otimes s\mapsto j_*[u\smile s]\),
is onto; for odd \(p\),
\(\mu_S(u\otimes(\beta v+F))=(uv,u\wedge F)\). Every such \(S\) is realized
by an explicit factor law. Finally, for every subgroup \(N\) of the kernel of
a minimum, \(E/N\to C_p^r\) is a minimum for its own inflation kernel,
against arbitrary finite competitors, and
\(N\mapsto\ker(H^3(C_p^r,\T)\to H^3(E/N,\T))\) is an order-reversing
embedding.
\end{mainthm}

For odd \(p\) this is Theorems~\ref{simall:whole-ordinary-minimum}
and~\ref{capall:all-minima} and Corollary~\ref{hqm:heredity}; for \(p=2\),
Theorem~\ref{two:value} and Corollary~\ref{two:all-minima}. At \(p=2\),
explicit substitutions prove the spanning property of the rows for
\(r\le7\), and counting dual obstructions gives existence for \(r\ge8\)
(Lemma~\ref{two:rows} and Appendix~\ref{two:small-rank-appendix}).

Theorem~\ref{intro:A} is the degree-three analogue of Schur's theorem. In
degree three the transgression is replaced by the differential \(d_2^{1,1}\),
and a central line of the kernel kills a subspace of dimension at most
\(\dim_kH^1(G,k)=r\) instead of at most one
(Theorem~\ref{dpc:p-group-capacity}); so the least kernel order
is about \(|H^3(G,\T)|^{1/r}\) rather than \(|H^2(G,\T)|\).
Theorem~\ref{intro:A} shows that this count is attained and that
the minima are rigid, with \(K=\Phi(E)\le Z(E)\) in place of
\(K\le Z(E)\cap[E,E]\). Unlike in degree two, the count is not always
attained: it fails for the cubic summand at \(r=5\)
(Theorem~\ref{intro:E}). In physical terms, Theorem~\ref{intro:A} gives the
least order of a single symmetry extension that trivializes all 't~Hooft
anomalies of a \((\Z/p)^r\) symmetry in \(1+1\) dimensions. Such a minimal
extension plays the role of a representation group, and it is always
central, with elementary abelian Frattini kernel.

In terms of \(p\)-group generation, every minimum is a quotient of the
\(p\)-covering group of \(C_p^r\), the central extension whose rows span
\(H^2(C_p^r,k)\) \cite[Theorem~2.2]{OBrienGeneration},
\cite[\S3.2]{EickOBrienEnumerating}; for \(p=2\) this is the universal
\(W\)-group \(W(r)\) of Adem, Karagueuzian and Min\'a\v{c}
\cite[Remark~3.5]{AdemKaragueuzianMinac}. The parametrization of central elementary Frattini quotients by subspaces
\(S\le H^2\) is classical. Theorem~\ref{intro:A} identifies the quotients
of order \(p^{r+m_r}\) that kill \(H^3\) and shows that these exhaust
the minimum covers, among covers with arbitrary kernels and actions. For \(r\ge3\) the total groups are
nonabelian, since a class killed by an abelian total group has vanishing
alternating form \cite[Theorem~3.2]{AngionoGalindo},
\cite[Propositions~3.14 and~3.17]{HLYYCrelle}; and the minimum is far from
unique (Remark~\ref{simstr:many-central-minima}).

\subsection{The method}

For any finite cover of a finite
\(p\)-group \(G\) whose kernel has \(p\)-valuation \(n\), the inflation kernel
on \(H^3(G,\T)\) has order at most \(p^{n\dim H^1(G,k)}\)
(Theorem~\ref{dpc:p-group-capacity}). Sylow and Frattini arguments reduce
the proof to a tower of central cyclic fibres, each of which contributes at
most one copy of \(H^1(G,k)\), through \(d_2^{1,1}\).

For the construction, the cover with rows \(S\) kills exactly the image of
\(\mu_S\) (Lemma~\ref{simstr:central-elementary-full-kernel}), so for odd
\(p\) one needs two-forms \(A_1,\ldots,A_{m_r}\) whose associated cubic map
to \(\Lambda^3V\) is surjective. A dimension count is not enough: two
two-forms on a five-dimensional space never generate
\(\Lambda^3V\) \cite[Theorem~10.1]{FrobergLofwalGeneric}. Instead we count
the dual cubic forms by their essential support, over the prime field
(Lemmas~\ref{simall:essential-support} and~\ref{simall:full-cubic-image}). At
\(p=2\) the cup square of a degree-one class is nonzero; there we give
explicit rows for \(r\le7\), with their spanning property proved by
direct substitutions in Appendix~\ref{two:small-rank-appendix}, and count
dual obstructions for \(r\ge8\) (Lemma~\ref{two:rows}).

For rigidity we prove a sharper bound for every other kind of kernel. If
the kernel of a cover
\(E\to C_p^r\) has order \(p^n\) and is \emph{not} a central elementary
abelian Frattini subgroup, then
\[
 \dim_k\ker\bigl(H^3(C_p^r,\T)\to H^3(E,\T)\bigr)\le r(n-1)
\]
(Theorems~\ref{capall:full-row-gap} and~\ref{two:full-row-gap}). We call
this the \emph{full-row loss}, since the capacity bound \(rn\) is lowered
by \(r\), one whole row. Since \(b_r>r(m_r-1)\), no minimum has such a
kernel. The proof follows a central series of the
kernel. The main case is an abelian kernel with a central line whose
quotient is central elementary. There the action gives a nonzero tensor in
\(V\otimes A^\vee\), which the cocycle identity places in the kernel of the
source map (Lemma~\ref{eqr:action-relation}). The space of multipliers that
survive to the third page is then bounded using the decomposable rows of
that map and the classical description of \(d_2^{0,2}\) as contraction
with the extension class (Appendix~\ref{capall:d2-subsection}; compare
\cite[Lemma~6.4]{SawinWoodUnramified}). At \(p=2\)
an invariant multiplier need not have an invariant bilinear lift; instead,
a Bockstein relation \(\sum_iv_i\,t(\lambda_i)=\Sq^1t(\tau)\) rules out
rank-one action tensors on elementary kernels (Lemma~\ref{two:syzygy}). The
same inequality shows that a partial target killed at its capacity order
\(p^{\lceil\dim U/r\rceil}\) has only central elementary minima
(Corollary~\ref{capall:partial}). For a whole-target minimum the source
map has a kernel of dimension less than \(r\), and this gives the
minimality of its quotients (Corollary~\ref{hqm:heredity}).

\subsection{The cubic summand and partial targets}

The same methods determine the cost of the summand \(\Lambda^3V\), spanned
by the classes \(j_*[u\smile v\smile w]\), which are called type-III in
discrete gauge theory \cite{deWildPropitius}. For this summand the capacity
bound is not always attained.

\begin{mainthm}[The cubic summand]
\label{intro:E}
Let \(p\) be odd. The four costs of \(\Lambda^3V\le H^3(C_p^r,\T)\) all equal
\(p^{t_r}\), where \(t_r=0\) for \(r\le2\), \(t_r=1\) for \(r=3,4\), \(t_r=3\)
for \(r=5\), and \(t_r=\lceil(r-1)(r-2)/6\rceil\) for \(r\ge6\). For
\(r\ge3\), \(r\ne5\), every minimum has central elementary Frattini kernel and
kills exactly \(\Lambda^3V\), and the fixed-base minima correspond to the
\(t_r\)-dimensional \(S\le\Lambda^2V\) with \(V\wedge S=\Lambda^3V\).
\end{mainthm}

This is Theorem~\ref{t3:cost}. At \(r=5\) the Fröberg--Löfwall relation
(Lemma~\ref{t3:five}) and the full-row loss rule out every kernel of order
\(p^2\), although the capacity bound allows it. The construction also shows
that for \(r\ge6\) prime to three, generic two-forms have maximal rank in
degree three over every field of characteristic different from two
(Corollary~\ref{t3:maximal-rank}). This is the exterior analogue, for
quadrics, of the theorem of Hochster and Laksov on linear syzygies of generic
forms \cite{HochsterLaksov}; it answers a question of Fröberg and Lundqvist
\cite[Question~5.2]{FrobergLundqvist} for two-forms in degree three in these
ranks, of which \(r=7,8\) were verified by computer by Fröberg and
Löfwall \cite[Theorem~10.5]{FrobergLofwalGeneric}, and for \(3\mid r\) it
gives maximal rank for every number \(t\ge(r-1)(r-2)/6\) of forms.

For a subgroup \(U\) one may compare the cost with the restriction index
\(\crk(G,U)\), the least index of a subgroup on which \(U\) restricts to zero.
Unlike in the single-class case, \(\crk(G,U)\) is not a lower bound for the
simultaneous cost, and minima of partial targets need not be central.

\begin{mainthm}[Partial targets]
\label{intro:D}
Let \(p\) be odd.
\begin{enumerate}[label=\textup{(\roman*)}]
\item Let \(A\in\Lambda^2V\) be nondegenerate on \(G=C_p^{2d}\), \(d\ge3\),
and \(U=V\wedge A\le\Lambda^3V\). All four costs of \(U\) equal \(p\), as
does the cost of each nonzero class of \(U\); but \(\crk(G,U)=p^d\). Up to
isomorphism over the identity of \(G\) there is exactly one minimum; its
total group has order \(p^{1+2d}\), exponent \(p\), and centre, commutator
subgroup and Frattini subgroup of order \(p\).
\item On \(G=C_p^3\) there is a two-dimensional \(U\le H^3(G,\T)\) whose four
costs equal \(p^2\) and which has a minimum with elementary abelian Frattini
kernel that is not central.
\end{enumerate}
\end{mainthm}

Part (i) is Theorem~\ref{symrig:minimum-and-rigidity} and
Corollary~\ref{symrig:unbounded-common-restriction-gap}, which treat
orthogonal sums of symplectic blocks with a radical; part (ii) is
Theorem~\ref{r3boundary:noncentral-minimum}. Thus the common restriction
index can exceed the simultaneous cost by the factor \(p^{d-1}\), which is
unbounded, while the simultaneous cost equals the largest cost of a single
class of \(U\). Moreover, three independent classes of \(U\) already
determine the minimum of part (i) (Remark~\ref{sparse:three-classes}).

\subsection{Single classes}
\label{intro:single}

Single classes are the subject of the companion paper \cite{SingleClassCost},
which shows that \(\crk(G,\omega)\le\efin(G,\omega)\) for every class
\(\omega\in H^3(G,\T)\) of every finite group \(G\), with equality for every
class of \(C_p^r\). None of the results of the present paper depends on
\cite{SingleClassCost}. A single class can cost much less than the whole target:
\([x_1x_2x_3]\in H^3(C_2^3,\T)\) is killed by \(D_8\times C_2\to C_2^3\)
(denoted \(D_4\times\Z_2\) there), with kernel of order two and row
\(x_1x_2\) in the notation of Section~\ref{two:section}
\cite[Appendix~D.14]{WangWenWitten}, while all of \(H^3(C_2^3,\T)\) costs
\(2^3\).

\subsection{Interpretations}

In terms of tensor categories, a killing cover \(E\to G\) with a
primitive of \(\pi^*\omega\) gives an exact sequence of tensor categories
ending in \(\VecCat_G^\omega\) \cite[Example~4.3]{EtingofGelakiExact}, and every
indecomposable semisimple module category over \(\VecCat_G^\omega\) is represented
by a pair \((H,\psi)\) with \(d\psi=\omega|_H\) and has rank \([G:H]\)
\cite[Example~2.1]{OstrikDouble}, \cite[Example~2.8]{Naidu}. So
\(\crk(G,\omega)\) is the least rank of such a module category. Physically,
these module categories describe gapped phases in \(1+1\) dimensions with
\(G\)-symmetry and anomaly \(\omega\), the rank being the number of vacua
\cite[Theorem~3]{ThorngrenWang},
\cite[\S3.5, Eq.~(3.48)]{BhardwajBottiniPajerSchaferNameki}; thus
\(\crk(G,\omega)\) is the least number of vacua of such a phase. For a
subgroup, the cost can be larger or smaller than the restriction index. For the
whole target, \(\crk(C_p^r,H^3(C_p^r,\T))=p^r\), since every subgroup of
\(C_p^r\) is a direct summand and \(H^3\) of a nontrivial group \(C_p^s\) is
nonzero; by Theorem~\ref{intro:A} the cost \(p^{m_r}\) is larger as soon as
\(r\ge6\), by the factor \(p^{m_r-r}\). For the symplectic targets of
Theorem~\ref{intro:D} the cost is smaller, by the factor \(p^{d-1}\).

\subsection{Relation to earlier work}

Adem and Pakianathan describe the mod-\(p\) cohomology of central Frattini
extensions of elementary abelian groups whose row space contains \(\beta V\)
\cite[Theorems~1.1 and~4.4]{AdemPakianathanCentralFrattini}; their
transgression is a precursor of the source map, which here has
circle coefficients and arbitrary row spaces. By Theorem~\ref{intro:E}, the
rows of a whole-target minimum never contain \(\beta V\) when \(r\ge3\)
(Remark~\ref{t3:remarks}). For central elementary extensions of exponent
\(p\), Peyre identifies the inflation kernel on the cubic part as a wedge
ideal \cite[Lemma~9.3]{PeyreHomogeneous} and describes the relevant
differentials \cite[\S5]{PeyreInvent}; Bogomolov, Böhning and Pirutka study
inflation kernels of central extensions of elementary abelian groups in stable
cohomology with \(\F_p\) coefficients \cite{BogomolovBohningPirutka}.
Huebschmann's crossed-pair sequence describes the degree-three inflation
kernel of an arbitrary extension \cite[Theorems~2 and~3]{HuebschmannCrossedPairs},
and Dekimpe, Hartl and Wauters construct the map
\(H^1(G,H^1(K,\T))\to H^3(G,\T)\) of the resulting seven-term sequence and
describe it by cocycles \cite[\S7 and \S10.4]{DHWSevenTerm}. Here such descriptions of the
inflation kernel are combined with the capacity bound and the full-row loss
to determine least kernel orders. Single-class extensions whose kernel order equals
the restriction index occur among the examples of
\cite[Appendix~D]{WangWenWitten} and \cite[\S5]{RobbinsSharpeVandermeulen}.

\subsection{Organization and conventions}

Section~\ref{basis:section} fixes bases and row completions,
Section~\ref{dpc:section} proves the capacity bound, and
Section~\ref{simall:section} constructs whole-target minima at odd primes.
Section~\ref{simstr:section} computes inflation kernels of central covers,
Section~\ref{capall:section} proves the full-row loss, and
Section~\ref{hqm:section} classifies all minima and their quotients at odd
primes. Section~\ref{two:section} treats \(p=2\), Section~\ref{t3:section}
the cubic summand, and Section~\ref{symrig:section} partial targets;
Section~\ref{further:section} states further questions.
Appendix~\ref{capall:d2-subsection} computes \(d_2^{0,2}\) for an abelian
kernel, and Appendix~\ref{two:small-rank-appendix} proves the small-rank
spanning assertions at two. We use normalized inhomogeneous cochains and the conventions of
\cite[Chapters~III and~V]{Brown}, with \(\T\) written additively. A
\emph{fixed-base isomorphism} is an isomorphism of extensions over the
identity of \(G\), with arbitrary identification of the kernels.

\subsection{Use of generative AI tools and of computer programs}
\label{intro:ai}

Generative AI tools were used substantially in the preparation of this
paper. ChatGPT and Codex (OpenAI) and Claude (Anthropic) were used to explore
the problems, to search the literature, to draft mathematical arguments and
text, to write and run the programs described below, and to revise the
manuscript. No AI tool is an author of this paper. The author is fully
responsible for its entire content, including the parts produced with AI
tools.

No proof in this paper depends on a computer calculation. The rows of
Table~\ref{two:table} were found by a computer search. Python programs,
with their outputs, that recheck these rows, the substitutions of
Appendix~\ref{two:small-rank-appendix}, the probability estimates and the
low-rank examples are included in the ancillary files accompanying this
preprint.
\section{Degree-three classes on an elementary abelian group}
\label{basis:section}

Throughout, \(p\) is a prime, \(k=\F_p\), \(j:k\hookrightarrow\T\) is
\(j(a)=a/p\), and \(G=C_p^r\) is written additively and identified with
\(k^r\). We put \(V=H^1(G,k)=\Hom(G,k)\), with coordinate characters
\(u_1,\ldots,u_r\), and for a finite cover \(\pi:E\twoheadrightarrow G\)
\[
 \Dk(E)=\ker\bigl(\pi^*:H^3(G,\T)\longrightarrow H^3(E,\T)\bigr),
\]
the \emph{inflation kernel} of \(E\).
For \(u\in V\) let \(\tilde u(g)\in\{0,\ldots,p-1\}\) be the standard
representative of \(u(g)\), and let
\(c_u(g,h)=(\tilde u(g)+\tilde u(h)-\widetilde{u}(g+h))/p\in\{0,1\}\) be its
carry; we write \(c_i=c_{u_i}\). The carry is a normalized \(k\)-valued
two-cocycle representing the Bockstein \(\beta u\) of
\(0\to k\to\Z/p^2\to k\to0\). For \(p\) odd,
\begin{equation}
 H^2(G,k)=\beta V\oplus\Lambda^2V,
 \label{simstr:degree-two-decomposition}
\end{equation}
the degree-two part of the description of \(H^*(C_p^r,\F_p)\) in
\cite[\S3.5]{BensonI}: carries represent the Bockstein classes, the ordered
bilinear cochain \(\sum_{a<b}\lambda_{ab}u_a(g)u_b(h)\) represents
\(\sum_{a<b}\lambda_{ab}u_a\wedge u_b\), and the alternating commutator
\(f(g,h)-f(h,g)\) of a cocycle \(f\) detects its \(\Lambda^2V\)-component.

\begin{lemma}[Degree-three classes]
\label{simact:elementary-ordinary-basis}
For every prime \(p\), \(H^3(G,\T)\) is elementary abelian of dimension
\[
 b_r=r+\binom r2+\binom r3=\frac{r(r^2+5)}6 .
\]
If \(p\) is odd, put
\begin{equation}
 \begin{gathered}
 Q_{ab}=\left[\frac{u_a(g)c_b(h,l)}p\right]\quad(1\le a,b\le r),\\
 T_{abc}=\left[\frac{u_a(g)u_b(h)u_c(l)}p\right]\quad(a<b<c).
 \end{gathered}
 \label{simact:ordinary-basis}
\end{equation}
Then \(Q_{ba}=Q_{ab}\), and the classes \(Q_{ab}\) (\(a\le b\)) and
\(T_{abc}\) form a basis. For odd \(p\), products of three characters behave
under \(j_*\) as exterior products: repeated characters give zero and
permutations act by their sign. Hence
\begin{equation}
 \begin{gathered}
 H^3(G,\T)=\Sym^2V\oplus\Lambda^3V,\\
 uv\leftrightarrow j_*[u\smile\beta v],\qquad
 u\wedge v\wedge w\leftrightarrow j_*[u\smile v\smile w],
 \end{gathered}
 \label{intro:ordinary-target}
\end{equation}
and this identification commutes with restriction to subgroups of \(G\).
\end{lemma}

\begin{proof}
The integral homology of \(C_p\) is \(\Z\) in degree zero, \(k\) in odd
degrees and zero in positive even degrees, and
\(H_1(C_p^{s},\Z)=k^s\), \(H_2(C_p^{s},\Z)=\Lambda^2(k^s)\)
\cite[Chapter~V, \S6]{Brown}. The K\"unneth sequence splits, and its
nonzero terms give
\[
 \begin{aligned}
 H_3(C_p^{r-1}\times C_p)\cong{}&H_3(C_p^{r-1})\oplus
 \bigl(H_2(C_p^{r-1})\otimes H_1(C_p)\bigr)\\
 &\oplus\operatorname{Tor}\bigl(H_1(C_p^{r-1}),H_1(C_p)\bigr)\oplus H_3(C_p),
 \end{aligned}
\]
where the last three summands are elementary of dimensions
\(\binom{r-1}2\), \(r-1\) and \(1\). By induction on \(r\),
\(H_3(G,\Z)\cong C_p^{b_r}\). (The structure of \(H_3\) of an abelian group
is classical: \(\Lambda^3G\) embeds in \(H_3(G,\Z)\) through the Pontryagin
product, with a functorially described cokernel
\cite{EilenbergMacLaneII,Breen}; here the two pieces have dimensions
\(\binom r3\) and \(r+\binom r2\).) Since \(\T\) is divisible,
\(H^3(G,\T)=\Hom(H_3(G,\Z),\T)\).

Let \(p\) be odd. The displayed cochains are cocycles because \(c_b\) is.
Let \(e_a\in G\) be the coordinate elements and put
\[
 \begin{aligned}
 z_a&=\sum_{t=0}^{p-1}[e_a\mid te_a\mid e_a],\qquad
 z_{abc}=\operatorname{Alt}[e_a\mid e_b\mid e_c]\quad(a<b<c),\\
 z_{ab}&=\Bigl(\sum_t[te_a\mid e_a]\Bigr)\times[e_b]
        +[e_a]\times\Bigl(\sum_t[te_b\mid e_b]\Bigr)\quad(a<b),
 \end{aligned}
\]
with the signed shuffle product of normalized bar chains. These are
cycles: \(\partial\sum_t[te_a\mid e_a]=p[e_a]\), the two boundaries in
\(z_{ab}\) cancel, and the coordinate elements commute. The pairing matrix
of the classes \(Q_{ab}\) (\(a\le b\)) and \(T_{abc}\) with these \(b_r\)
cycles is
diagonal with entries \(1/p\): for \(Q_{ab}\) on \(z_{ab}\) only
\([e_a\mid(p-1)e_b\mid e_b]\) contributes, \(Q_{ba}\) pairs equally through
the other shuffle term, and on \(z_{abc}\) only the ordered term contributes
to \(T_{abc}\). So the classes are a basis and \(Q_{ba}=Q_{ab}\). For
characters \(u,v\), the \(k\)-valued one-cochains \(-u(g)^2/2\) and
\(-u(g)v(g)\) have coboundaries \(u\smile u\) and
\(u\smile v+v\smile u\); cupping with a character and applying \(j\) gives
the exterior relations. Restriction commutes with characters, Bocksteins
and cup products.
\end{proof}

For a subspace \(S\le\beta V\oplus\Lambda^2V\) the \emph{source map} is
\begin{equation}
 \mu_S:V\otimes S\longrightarrow\Sym^2V\oplus\Lambda^3V,\qquad
 u\otimes(\beta v+F)\longmapsto(uv,\,u\wedge F).
 \label{simstr:ordinary-source-map}
\end{equation}
By Lemma~\ref{simact:elementary-ordinary-basis} it is
\(u\otimes s\mapsto j_*[u\smile s]\). Its role is explained by the following
completion lemma, which is valid for every prime.

\begin{lemma}[Row completions]
\label{singleea:row-completion}
Let \(k^s\to E\xrightarrow{\pi}G\) be a central extension with normalized
section law \((a,g)(b,h)=(a+b+f(g,h),g+h)\). For a homomorphism
\(\eta:G\to\Hom(k^s,k)\) put
\[
 C_\eta((a,g),(b,h))=j(\eta(g)(b)),\qquad
 L_\eta(g,h,l)=j(\eta(g)(f(h,l))).
\]
Then \(L_\eta\) is a normalized cocycle and \(DC_\eta=\pi^*L_\eta\). If
\(\omega\) is a normalized cocycle with \(\omega-L_\eta=Db_0\), \(b_0\)
normalized, then \(C_\eta+\pi^*b_0\) is a normalized primitive of
\(\pi^*\omega\) on \(E\).
\end{lemma}

\begin{proof}
On \(((a,g),(b,h),(c,l))\) the four faces give
\(DC_\eta=j\bigl(\eta(h)(c)-\eta(g+h)(c)+\eta(g)(b+c+f(h,l))
-\eta(g)(b)\bigr)=\pi^*L_\eta\). Since \(\pi\) is onto, \(DL_\eta=0\). The
last assertion follows by applying \(D\).
\end{proof}

Thus, with \(\eta(g)=u(g)\lambda\), the class \(j_*[u\smile\lambda f]\)
lies in \(\Dk(E)\) for every \(u\in V\) and \(\lambda\in(k^s)^\vee\), and
every representative of every class in the span of these classes has a
primitive on the same group \(E\).
\section{The capacity bound over a finite \texorpdfstring{\(p\)}{p}-group}
\label{dpc:section}

The lower bound in Theorem~\ref{intro:A} holds over every finite
\(p\)-group. Throughout, \(\T\) has the trivial action.

\begin{lemma}[A central cyclic fibre]
\label{dpc:cyclic-fibre}
Let \(1\to C_p\to X\xrightarrow{q}Y\to1\) be a central extension of finite
groups. Then
\[
 \ker\bigl(q^*:H^3(Y,\T)\to H^3(X,\T)\bigr)
 =\im\bigl(d_2^{1,1}:H^1(Y,k)\to H^3(Y,\T)\bigr),
\]
an elementary abelian group of order at most \(p^{\dim_kH^1(Y,k)}\).
\end{lemma}

\begin{proof}
The periodic resolution of \(C_p\) gives \(H^1(C_p,\T)=\T[p]\cong k\) and
\(H^2(C_p,\T)=\T/p\T=0\) \cite[Chapter~I, \S6]{Brown}. In the
Lyndon--Hochschild--Serre spectral sequence
\(H^a(Y,H^b(C_p,\T))\Rightarrow H^{a+b}(X,\T)\)
\cite[Chapter~VII, \S6]{Brown}, the only differentials entering the
bottom term of total degree three are \(d_2^{1,1}\) and \(d_3^{0,2}\), and
the source of the latter is zero. Hence
\(E_\infty^{3,0}=H^3(Y,\T)/\im d_2^{1,1}\); the edge map is inflation.
Centrality makes the coefficients of \(E_2^{1,1}\) trivial, so its source
is \(H^1(Y,k)\).
\end{proof}

\begin{theorem}[Capacity]
\label{dpc:p-group-capacity}
Let \(G\) be a finite \(p\)-group, \(d=\dim_kH^1(G,k)\), and let
\(\pi:F\twoheadrightarrow G\) be any surjection of finite groups, with
kernel \(K\). Put \(\mathcal L=\ker(H^3(G,\T)\to H^3(F,\T))\) and
\(n=v_p|K|\). Then
\[
 |\mathcal L|\le p^{dn},\qquad p^n\mathcal L=0.
\]
\end{theorem}

\begin{proof}
Let \(F_0\) be a Sylow \(p\)-subgroup of \(F\). The index of \(F_0K\) in \(F\)
divides \([F:F_0]\), which is prime to \(p\), and equals the index of
\(\pi(F_0)\) in the \(p\)-group \(G\); so \(\pi(F_0)=G\) and
\(|F_0\cap K|=p^n\). Let \(H\le F_0\) be minimal among subgroups mapping onto
\(G\), and \(J=H\cap K\). A maximal subgroup of \(H\) not containing \(J\)
would supplement \(J\) and still map onto \(G\); hence \(J\le\Phi(H)\), and
\(|J|=p^t\) with \(t\le n\). Every class of \(\mathcal L\) vanishes on
\(H\).

Since \(H\) is a \(p\)-group, every nontrivial normal subgroup of a
quotient of \(H\) meets its centre. So there is a chain
\(1=P_0<P_1<\dots<P_t=J\) of normal subgroups of \(H\) with
\(P_{i+1}/P_i\) central of order \(p\) in \(H/P_i\). Put
\(Q_i=H/P_{t-i}\), so that \(Q_t\to\dots\to Q_0=G\). The kernel of
\(Q_i\to G\) lies in \(\Phi(Q_i)\), so every character \(Q_i\to k\) factors
through \(G\) and \(\dim_kH^1(Q_i,k)=d\). Let
\(U_i=\ker(H^3(G,\T)\to H^3(Q_i,\T))\). An original class enters \(U_i\)
exactly when its inflation to \(Q_{i-1}\) lies in the kernel of
\(Q_{i-1}\leftarrow Q_i\), so inflation to \(Q_{i-1}\) gives an exact
sequence
\[
 0\longrightarrow U_{i-1}\longrightarrow U_i\longrightarrow
 \ker\bigl(H^3(Q_{i-1},\T)\to H^3(Q_i,\T)\bigr),
\]
whose right term is elementary of order at most \(p^d\) by
Lemma~\ref{dpc:cyclic-fibre}. Starting from \(U_0=0\) we get
\(|U_t|\le p^{dt}\) and \(p^tU_t=0\), and \(\mathcal L\le U_t\).
\end{proof}

\begin{corollary}[The whole-target lower bound]
\label{dpc:whole-elementary-lower-bound}
For every prime \(p\) and every \(r\ge1\), every finite cover killing
\(H^3(C_p^r,\T)\) has kernel order divisible by
\(p^{m_r}\), \(m_r=\lceil b_r/r\rceil=\lceil(r^2+5)/6\rceil\). More
generally, a finite cover killing a subgroup \(U\le H^3(C_p^r,\T)\) has
kernel order divisible by \(p^{\lceil\dim_kU/r\rceil}\).
\end{corollary}

\begin{proof}
Here \(d=r\), and \(H^3(C_p^r,\T)\) is elementary of dimension \(b_r\) by
Lemma~\ref{simact:elementary-ordinary-basis}. Theorem~\ref{dpc:p-group-capacity}
gives \(\dim_kU\le r\,v_p|K|\).
\end{proof}

For \(r=1,\dots,10\) the exponents \(m_r\) are
\(1,2,3,4,5,7,9,12,15,18\); thus \(m_r=r\) for \(r\le5\), and \(m_r>r\)
first at \(r=6\), where \(b_6=41\) forces \(p^7\).
\section{Whole-target minima at odd primes}
\label{simall:section}

Let \(p\) be odd and \(m=m_r=\lceil b_r/r\rceil\). Since
\(m-r\ge(r^2+5)/6-r=(r-1)(r-5)/6\), we have \(m\ge r\), with equality
exactly for \(r\le5\). For \(A_1,\ldots,A_m\in\Lambda^2V\) define
\[
 \begin{gathered}
 \Psi_A:\Lambda^2V\oplus V^{\oplus(m-r)}\longrightarrow\Lambda^3V,\\
 \Psi_A(u_a\wedge u_b,0)=u_a\wedge A_b-u_b\wedge A_a,\qquad
 \Psi_A\bigl(0,(v_i)_{i>r}\bigr)=\sum_{i=r+1}^mv_i\wedge A_i .
 \end{gathered}
\]
The cover of Theorem~\ref{simall:whole-ordinary-minimum} below kills all of
\(H^3(G,\T)\) as soon as \(\Psi_A\) is onto. A dimension count cannot
decide whether it is: two two-forms on a five-dimensional space never
generate \(\Lambda^3V\) (Lemma~\ref{t3:five}). Instead we count the possible
dual obstructions.

\begin{lemma}[The essential support of a dual cubic form]
\label{simall:essential-support}
For \(0\ne\varphi\in(\Lambda^3V)^*\) let \(L_\varphi:\Lambda^2V\to V^*\),
\(L_\varphi(A)(v)=\varphi(v\wedge A)\), and
\(W_\varphi=\im L_\varphi\), of dimension \(s\). Then \(s\ge3\), and
\(W_\varphi\) is the smallest subspace \(W\le V^*\) with
\(\varphi\in\Lambda^3W\), where \((\Lambda^3V)^*\) is identified with
\(\Lambda^3V^*\). If \(A_1,\ldots,A_m\) are independent and
uniform in \(\Lambda^2V\), then
\(\Pr(\varphi\circ\Psi_A=0)=p^{-(ms-s(s+1)/2)}\).
\end{lemma}

\begin{proof}
The radical \(\{v:\varphi(v\wedge x\wedge y)=0\ \forall x,y\}\) is
\(W_\varphi^\perp\); in a basis adapted to it, every coefficient of
\(\varphi\) involving the radical vanishes, so
\(\varphi\in\Lambda^3W_\varphi\), and conversely
\(\varphi\in\Lambda^3W\) forces \(W^\perp\) into the radical. A nonzero
cubic form needs \(s\ge3\). Put \(M_{ab}=\varphi(u_a\wedge A_b)\). The
columns of \(M\), the coordinate vectors of the \(L_\varphi(A_b)\), are
independent uniform vectors of \(W_\varphi\), and the first summand of
\(\Psi_A\) is annihilated exactly when \(M\) is symmetric. Viewing \(M\) as
an element of \(V^*\otimes V^*\), the matrices with all columns in
\(W_\varphi\) form \(W_\varphi\otimes V^*\), of dimension \(rs\), and the
symmetric ones among them lie in
\((W_\varphi\otimes V^*)\cap(V^*\otimes W_\varphi)=W_\varphi\otimes W_\varphi\)
and form the space of symmetric tensors there, of dimension
\(s(s+1)/2\). Each of the \(m-r\) further vectors \(L_\varphi(A_i)\) vanishes
with probability \(p^{-s}\), independently.
\end{proof}

\begin{lemma}[A full cubic image over each prime field]
\label{simall:full-cubic-image}
For every odd prime \(p\) and every \(r\ge3\) there are
\(A_1,\ldots,A_{m_r}\in\Lambda^2\F_p^r\) for which \(\Psi_A\) is onto.
\end{lemma}

\begin{proof}
If \(\Psi_A\) is not onto, a nonzero projective form \(\varphi\) annihilates
its image. Choosing first the essential support and then a projective
element of its third exterior power, the forms of support dimension \(s\)
number at most \(\gauss rs_p(p^{\binom s3}-1)/(p-1)\), where
\(\gauss rs_p=\prod_{i=1}^s(p^{r-s+i}-1)/(p^i-1)\). By
Lemma~\ref{simall:essential-support} the failure probability is at most
\[
 \sum_{s=3}^r\gauss rs_p\frac{p^{\binom s3}-1}{p-1}\,
 p^{-ms+s(s+1)/2}.
\]
Since \(\binom r3+r(r+1)/2=b_r\le mr\), the term \(s=r\) is less than
\(1/(p-1)\le1/2\). For \(s<r\), bounding each numerator factor by
\(p^{r-s+i}\) and using
\(\prod_{i=1}^s(1-p^{-i})\ge1-\sum_{i=1}^sp^{-i}>1-\frac1{p-1}\ge\frac12\)
gives \(\gauss rs_p<2p^{s(r-s)}\), so the term is less than
\(\frac2{p-1}p^{-\Delta_s}\le3^{-\Delta_s}\), where
\[
 \Delta_s=ms-\frac{s(s+1)}2-s(r-s)-\binom s3
 =s(m-r)-\frac{s(s-1)(s-5)}6 .
\]
As a function of a real variable, \(\Delta_s''=2-s<0\) on \([3,r-1]\), so
\(\Delta_s\) is bounded below there by its smaller endpoint value. For
\(r=4,5\) (where \(m=r\)) one has \(\Delta_3=\Delta_4=2\). For \(r=6\)
(\(m=7\)) one has \(\Delta_3=\Delta_5=5\). For \(r\ge7\), using
\(m-r\ge(r-1)(r-5)/6\),
\[
 \Delta_3\ge\frac{(r-3)^2}2\ge r-1,\qquad
 \Delta_{r-1}\ge\frac{(r-1)(2r-7)}6\ge r-1 .
\]
Hence the failure probability is at most \(\frac12\) for \(r=3\), at most
\(\frac12+\frac29\) for \(r=4,5\), and at most
\(\frac12+(r-3)3^{-(r-1)}\le\frac12+\frac1{81}\) for \(r\ge6\). It is less
than one, so a good tuple exists over \(\F_p\).
\end{proof}

\begin{theorem}[The whole-target minimum at odd primes]
\label{simall:whole-ordinary-minimum}
Let \(p\) be odd and \(r\ge1\). Then
\[
 \efin\bigl(C_p^r,H^3(C_p^r,\T)\bigr)=\eab=\ecent=\eea=p^{m_r}.
\]
Let \(A_1,\ldots,A_m\) be as in Lemma~\ref{simall:full-cubic-image} if
\(r\ge3\), and \(A_i=0\) if \(r\le2\). Write
\(\widehat A_i(g,h)=\sum_{a<b}\lambda_{i,ab}u_a(g)u_b(h)\) for the ordered
bilinear representative of \(A_i=\sum_{a<b}\lambda_{i,ab}u_a\wedge u_b\),
and put \(f_i=c_i+\widehat A_i\) for \(i\le r\) and \(f_i=\widehat A_i\) for
\(r<i\le m\). The group \(E=k^m\times G\) with
\[
 (a,g)(b,h)=(a+b+f(g,h),g+h)
\]
is a minimum: its kernel \(k^m\) is central and equal to \(\Phi(E)\), \(E\)
has class at most two and exponent \(p^2\), and every normalized cocycle
representing a class of \(H^3(G,\T)\) has a normalized primitive on \(E\).
\end{theorem}

\begin{proof}
The rows \(f_j\) are normalized cocycles, so the law is associative, and
the kernel \(K=k^m\times0\) is central of order \(p^m\). The lift of
\(e_a\) has \(p\)-th power the \(a\)-th kernel generator, since the bilinear
rows vanish on an axis and the carry sums to one; so \(E\) has exponent
\(p^2\), and class at most two since \(K\) is central and \(G\) abelian.

Let \(\lambda_i(b)=b_i\) and apply Lemma~\ref{singleea:row-completion}
with \(\eta(g)=u_a(g)\lambda_i\): the classes \(L_{ai}=j_*[u_a\smile f_i]\)
lie in \(\Dk(E)\). In the notation \eqref{intro:ordinary-target},
\(L_{ai}=(u_au_i,u_a\wedge A_i)\) for \(i\le r\) and
\(L_{ai}=(0,u_a\wedge A_i)\) for \(i>r\). The combinations of these
classes with zero quadratic part are spanned by
\(L_{ab}-L_{ba}\) (\(a<b\)) and \(L_{ai}\) (\(i>r\)), whose cubic parts span
\(\im\Psi_A=\Lambda^3V\). Subtracting cubic classes from the \(L_{ab}\)
gives every \(Q_{ab}\). Hence \(\Dk(E)=H^3(G,\T)\), and the primitive for a
prescribed cocycle is \(\sum t_{ai}C_{ai}+\pi^*b\) as in
Lemma~\ref{singleea:row-completion}. With
Corollary~\ref{dpc:whole-elementary-lower-bound}, all four costs equal
\(p^m\).

Finally \(K=\Phi(E)\). The \(p\)-th powers give the first \(r\) kernel
coordinates. If \(r\ge6\), the extra forms \(A_{r+1},\ldots,A_m\) are
linearly independent, since a relation among them would bound the span of
the \(L_{ai}\) by \(r(m-1)<b_r\); the commutators of lifts, whose
coordinates \(i>r\) are \(\widehat A_i(g,h)-\widehat A_i(h,g)\), therefore
map onto the remaining coordinates. Thus \(K\le E^p[E,E]=\Phi(E)\), and \(\Phi(E)\le K\) because
\(E/K\) is elementary.
\end{proof}

\begin{remark}
\label{simact:small-rank-rows}
For \(r\le5\) explicit rows are
\[
 (A_1,\ldots,A_5)=(u_1\wedge u_3,\,-u_2\wedge u_5,\,-u_3\wedge u_4,\,
 -u_2\wedge u_4,\,u_1\wedge u_5),
\]
with coordinates beyond \(r\) set to zero. For \(r=3\),
\(\Psi_A(u_1\wedge u_2)=u_1\wedge u_2\wedge u_3\). For \(r=4\), the minor of
\(\Psi_A\) with rows \(u_{123},u_{124},u_{134},u_{234}\) and columns
\(u_1\wedge u_2,u_1\wedge u_3,u_1\wedge u_4,u_2\wedge u_3\) is
\[
 \begin{pmatrix}
 1&0&0&0\\0&0&-1&0\\0&-1&-1&0\\0&0&0&-1
 \end{pmatrix},\qquad\det=1 .
\]
For \(r=5\), in the lexicographic bases of \(\Lambda^2V\) and \(\Lambda^3V\),
\[
 \Psi_A=\begin{pmatrix}
 1&0&0&0&0&0&0&0&0&0\\
 0&0&-1&0&0&0&0&0&0&0\\
 -1&0&0&0&0&0&-1&0&0&0\\
 0&-1&-1&0&0&0&0&0&0&0\\
 0&0&0&-1&0&0&0&0&-1&0\\
 0&0&0&0&0&0&0&0&0&-1\\
 0&0&0&0&-1&0&0&1&0&0\\
 0&0&0&0&-1&0&0&0&0&0\\
 0&0&0&0&0&-1&0&0&0&1\\
 0&0&0&0&0&0&0&0&1&0
 \end{pmatrix},\qquad\det=1 .
\]
Both determinants are computed over \(\Z\) by expansion along the rows and
columns with a single nonzero entry. So \(\Psi_A\) is onto over every
\(\F_p\), \(p\) odd, and
Theorem~\ref{simall:whole-ordinary-minimum} gives explicit minima of kernel
order \(p^r\) for \(r\le5\).
\end{remark}
\section{Central kernels}
\label{simstr:section}

In this section \(p\) is any prime. We compute the inflation kernel of a
central Frattini cover of \(G=C_p^r\) from its factor rows, and bound it when
the kernel has cyclic factors of order larger than \(p\).

\begin{lemma}[Minima are Frattini]
\label{simstr:minimum-frattini}
Let \(U\le H^3(G,\T)\) and let \(\pi:E\twoheadrightarrow G\) be a finite
cover of least kernel order among all finite covers killing \(U\). Then
\(E\) is a \(p\)-group and \(\ker\pi=\Phi(E)\).
\end{lemma}

\begin{proof}
By the first paragraph of the proof of Theorem~\ref{dpc:p-group-capacity},
a Sylow \(p\)-subgroup of \(E\) maps onto \(G\); it kills \(U\), and its
kernel is a Sylow subgroup of \(\ker\pi\). Hence \(\ker\pi\) and \(E\) are
\(p\)-groups. A maximal subgroup \(M\) of \(E\) not containing
\(K=\ker\pi\) would satisfy \(MK=E\) and kill \(U\) with a smaller kernel.
So \(K\le\Phi(E)\), and \(\Phi(E)=E^p[E,E]\le K\) because \(E/K\) is
elementary abelian.
\end{proof}

\begin{lemma}[High cyclic factors lose a row]
\label{simstr:central-capacity-loss}
Let \(1\to K\to E\xrightarrow{\pi}G\to1\) be central with \(K\le\Phi(E)\), and
write \(K=\bigoplus_{i=1}^dC_{p^{e_i}}\) with generators \(z_i\),
\(n=\sum_ie_i\) and \(\ell=\#\{i:e_i>1\}\). Let \(f:G^2\to K\) be a normalized
factor and \(F_i=\chi_i\circ f\), where \(\chi_i:K\to k\) reduces the
\(i\)-th coordinate modulo \(p\). Then:
\begin{enumerate}[label=\textup{(\roman*)}]
\item the transgression \(\Hom(K,k)\to H^2(G,k)\) is injective and sends
\(\chi_i\) to \(-[F_i]\); so \([F_1],\ldots,[F_d]\) are linearly
independent;
\item \(\ell\le r\);
\item \(\dim_k\Dk(E)\le rd+\binom\ell2\); in particular, if \(\ell>0\), then
\(\dim_k\Dk(E)\le r(n-1)\).
\end{enumerate}
\end{lemma}

\begin{proof}
(i) In the five-term sequence of \(E\to G\) with coefficients \(k\), every
character of \(E\) vanishes on \(\Phi(E)\supseteq K\), so the transgression
is injective. Extending \(\chi_i\) to the cochain \((a,g)\mapsto\chi_i(a)\),
whose coboundary is \(-F_i\), identifies it.

(ii) The group \(E\) has class at most two, and for lifts \(x,y\) we have
\([x,y]^p=[x^p,y]=1\) because \(x^p\in K\le Z(E)\). In a coordinate with
\(e_i>1\) commutators therefore lie in \(pC_{p^{e_i}}\), so the alternating
commutator \(F_i(g,h)-F_i(h,g)\) of \(F_i\) vanishes. The classes in
\(H^2(G,k)\) with zero alternating commutator form an \(r\)-dimensional
space: \(\beta V\) for odd \(p\), by
\eqref{simstr:degree-two-decomposition}; for \(p=2\), where
\(H^*(G,k)=k[x_1,\ldots,x_r]\) with \(x_a=u_a\), again \(\beta V\), the span
of the classes \(x_a^2=\beta u_a\), represented by the carries
\(c_a(g,h)=g_ah_a\), since the class
\(x_ax_b\) (\(a<b\)) is represented by \(g_ah_b\), with commutator
\(g_ah_b+g_bh_a\). The \(\ell\) independent classes \([F_i]\), \(e_i>1\), lie
in this space.

(iii) In the spectral sequence \(H^a(G,H^b(K,\T))\Rightarrow H^{a+b}(E,\T)\)
only \(d_2^{1,1}\) and \(d_3^{0,2}\) enter the base term of degree three.
The action is trivial, so \(E_2^{1,1}=\Hom(G,K^*)\) with
\(K^*=\Hom(K,\T)\); every such homomorphism lands in \(K^*[p]\), of
dimension \(d\), so \(\dim\im d_2^{1,1}\le rd\).

Next, \(E_2^{0,2}=H^2(K,\T)=\Hom(\Lambda^2K,\T)\), a multiplier being
identified with its alternating commutator \(B\). Putting
\(\gamma(z_a,z_b)=B(z_a,z_b)\) for \(a<b\) and \(\gamma(z_a,z_b)=0\)
otherwise defines a bicharacter with \(\gamma-\gamma^t=B\), invariant because
the action is trivial. By Proposition~\ref{capall:d2-abelian},
\(d_2^{0,2}(B)=-[B^\sharp f]\), where \(B^\sharp(x)=B(x,\cdot\,)\). Let
\(z_b\) be a generator with \(e_b=1\). Evaluation at \(z_b\) is a
homomorphism of trivial modules \(\operatorname{ev}_{z_b}:K^*\to\T[p]\), and
\(j\) restricts to an isomorphism \(j:k\to\T[p]\); write
\(j_*^{[p]}:H^2(G,k)\to H^2(G,\T[p])\) for the induced isomorphism. Since
\(B(\cdot,z_b)\) is killed by \(p\), the coordinate of \(f(g,h)\) at \(z_a\)
enters \(B(f(g,h),z_b)\) only through its reduction \(F_a(g,h)\), and in
\(H^2(G,\T[p])\)
\begin{equation}
 (\operatorname{ev}_{z_b})_*\bigl(d_2^{0,2}B\bigr)
 =-j_*^{[p]}\Bigl[\sum_aB_{ab}F_a\Bigr],\qquad B(z_a,z_b)=j(B_{ab}).
 \label{simstr:low-column}
\end{equation}
(The class must be read in \(H^2(G,\T[p])\cong H^2(G,k)\): composed into
\(H^2(G,\T)\), the map \(j_*\) kills \(\beta V\), which contains the
\([F_a]\) with \(e_a>1\) by part~(ii).) If \(d_2^{0,2}B=0\), the left side
vanishes, and independence of the \([F_a]\) in \(H^2(G,k)\) gives
\(B(z_a,z_b)=0\) for every \(a\) and every \(b\) with \(e_b=1\). So
\(E_3^{0,2}=\ker d_2^{0,2}\) is contained in
\(\Hom(\Lambda^2\overline K,\T)\), where \(\overline K\) is the quotient of
\(K\) by its generators of order \(p\); this group has \(\binom\ell2\) cyclic
factors, so each of its subgroups is generated by \(\binom\ell2\)
elements. The target \(H^3(G,\T)/\im d_2^{1,1}\) of
\(d_3^{0,2}\) is elementary, so the image of \(d_3^{0,2}\) has dimension at
most \(\binom\ell2\). This proves the first bound. Finally \(n\ge d+\ell\), and
for \(1\le\ell\le r\), \(r\ell-\binom\ell2=r+(\ell-1)(r-\ell/2)\ge r\); so
\(rd+\binom\ell2\le r(n-\ell)+\binom\ell2\le r(n-1)\).
\end{proof}

\begin{lemma}[The inflation kernel of a central elementary Frattini cover]
\label{simstr:central-elementary-full-kernel}
Let \(E\to G\) be a cover with kernel \(K=k^s\le Z(E)\cap\Phi(E)\) and
normalized factor \(f:G^2\to K\), and put
\[
 t_f:K^\vee=\Hom(K,k)\longrightarrow H^2(G,k),\qquad t_f(\lambda)=[\lambda f],
 \qquad S=\im t_f .
\]
Then \(t_f\) is injective, the term \(E_3^{0,2}\) of the spectral sequence
with coefficients \(\T\) is zero, and
\begin{equation}
 \Dk(E)=\im\mu_f,\qquad \mu_f:V\otimes S\to H^3(G,\T),\quad
 u\otimes[\lambda f]\mapsto j_*[u\smile\lambda f].
 \label{simstr:exact-source-kernel}
\end{equation}
For odd \(p\), \(\mu_f\) is the source map \(\mu_S\) of
\eqref{simstr:ordinary-source-map}.
\end{lemma}

\begin{proof}
Injectivity is Lemma~\ref{simstr:central-capacity-loss}(i). All generators
have order \(p\), so the proof of part (iii) gives \(E_3^{0,2}=0\), and
\(\Dk(E)=\im d_2^{1,1}\). With coefficients \(k\), the factor-cup formula
for \(d_2\) on row one \cite[Chapter~III, \S6, Theorem~4]{HochschildSerreOriginal}
and Lemma~\ref{simstr:central-capacity-loss}(i) give
\(d_2^{1,1}(u\otimes\lambda)=\pm[u\smile\lambda f]\) for
\(u\in V\), \(\lambda\in K^\vee\). The coefficient
map \(j\) induces an isomorphism \(\Hom(G,K^\vee)\to\Hom(G,K^*)\) on
\(E_2^{1,1}\), so by naturality \(\im d_2^{1,1}=\im\mu_f\) with coefficients
\(\T\). The inclusion \(\im\mu_f\subseteq\Dk(E)\) is also
Lemma~\ref{singleea:row-completion}.
\end{proof}

\begin{corollary}[Abelian inverse images]
\label{eqr:inverse-image}
Let \(Q\to G\) be a cover with kernel \(A=k^a\le Z(Q)\cap\Phi(Q)\), and let
\(1\to R\to E\to Q\to1\) be central with \(R\cong C_p\). Then the inverse
image of \(A\) in \(E\) is abelian.
\end{corollary}

\begin{proof}
The inverse image is a central extension of \(A\) by \(R\), and its
commutator pairing \(A\times A\to R\) is the alternating form of the
restriction to \(A\) of the class of \(E\). Push this class into
\(H^2(Q,\T)\) along the injection \(R\cong k\xrightarrow{j}\T\). The image of
restriction \(H^2(Q,\T)\to H^2(A,\T)\) is \(E_\infty^{0,2}\subseteq
E_3^{0,2}=0\) for \(A\to Q\to G\). So the pairing vanishes.
\end{proof}
\section{The full-row loss}
\label{capall:section}

In this section \(p\) is odd, except that Lemma~\ref{eqr:budget-lemma}, the
setting of Section~\ref{cap2:section}, Lemma~\ref{eqr:action-relation} and
the first formula in \eqref{cap2:connecting-formula} hold for every prime
with the same proofs; at \(p=2\) the second formula is to be read with the
product \(\alpha(a)u\in H^2(G,k)\) in place of \(\alpha(a)\wedge u\), as in
\eqref{two:delta}. We show that for a kernel which is not central elementary Frattini,
the capacity bound of Theorem~\ref{dpc:p-group-capacity} is lowered by a
whole row, of dimension \(r\).

The proof runs along a central series of the kernel. Non-Frattini kernels and
the inductive steps are handled by the capacity bound
(Lemma~\ref{eqr:budget-lemma}), and central kernels with a cyclic factor of
order \(p^2\) by Lemma~\ref{simstr:central-capacity-loss}. The remaining case
is an abelian kernel \(K\) with a central line \(R\) such that \(K/R\) is
central elementary in \(E/R\) but \(K\) is not central in \(E\). There the
inflation kernel of \(E\) is the image of \(d_2^{1,1}\), inherited from
\(E/R\) up to one connecting term, plus the image of \(d_3^{0,2}\) on the
multipliers of \(K\) that survive to the third page. The action of \(G\) on
\(K\) produces a nonzero tensor in the kernel of the source map of \(E/R\)
(Lemma~\ref{eqr:action-relation}), so \(E/R\) already loses at least one
dimension; Theorem~\ref{capall:noncentral-lift} shows that the surviving
multipliers contribute at most as many dimensions as are lost in this way, using
Appendix~\ref{capall:d2-subsection} and the decomposable rows of the source
map. Besides Theorem~\ref{dpc:p-group-capacity}, which for a kernel of
\(p\)-power order gives
\begin{equation}
 \dim\Dk(E)\le r\log_p|\ker(E\to G)|,
 \label{eqr:capacity}
\end{equation}
we use the following consequence of it.

\begin{lemma}[Composition]
\label{eqr:budget-lemma}
If \(K=\ker(E\to G)\) equals \(\Phi(E)\) and \(R\le K\) is normal in \(E\) of
order \(p^s\), then
\begin{equation}
 \dim\Dk(E)\le\dim\Dk(E/R)+rs .
 \label{eqr:budget}
\end{equation}
\end{lemma}

\begin{proof}
Since \(\Phi(E/R)=K/R\), \(\dim H^1(E/R,k)=r\). As in the proof of
Theorem~\ref{dpc:p-group-capacity}, \(\Dk(E)/\Dk(E/R)\) embeds in
\(\ker(H^3(E/R,\T)\to H^3(E,\T))\), which has order at most \(p^{rs}\) by
that theorem.
\end{proof}

\subsection{The action tensor}
\label{cap2:section}

Throughout this subsection, \(E\to G\) has abelian kernel \(K=\Phi(E)\),
\(R\cong C_p\) lies in \(K\cap Z(E)\), and \(A=K/R\cong k^a\) is central in
\(Q=E/R\); then \(A=\Phi(Q)\). Identify \(R\) with \(k\). Conjugation gives
an action \(\rho:G\to\Aut(K)\) with
\((\rho_g-1)K\subseteq R\) and \((\rho_g-1)R=0\). Since \(pK\subseteq R\),
\(K\) is either elementary or \(C_{p^2}\oplus C_p^{a-1}\). Choose
\(\chi\in K^*=\Hom(K,\T)\) extending \(j\) on \(R\), of order \(p\) in the
first case and \(p^2\) in the second, and define the \emph{action tensor}
\(\alpha\in\Hom(G,A^\vee)=V\otimes A^\vee\) by
\begin{equation}
 \chi\bigl((\rho_g-1)x\bigr)=j\,\alpha_g(\bar x)\qquad(x\in K).
 \label{eqr:alpha}
\end{equation}
It is additive in \(g\) because \((\rho_g-1)(\rho_h-1)=0\), and nonzero
exactly when \(K\) is not central. We also view \(\alpha\) as the map
\(A\to V\), \(\alpha(a)(g)=\alpha_g(a)\). With the action
\((g\phi)(x)=\phi(\rho_{-g}x)\) on \(K^*\) there is an exact sequence of
\(G\)-modules with trivial outer terms
\begin{equation}
 0\longrightarrow A^\vee\xrightarrow{i}K^*\xrightarrow{\res_R}k\longrightarrow0,
 \qquad i(\lambda)(x)=j\lambda(\bar x).
 \label{cap2:dual-sequence}
\end{equation}
Write \(p\chi=i(\tau)\); thus \(\tau=0\) if \(K\) is elementary and
\(\tau\ne0\) otherwise. Let \(f\) be a normalized factor of \(E\to G\),
\(\bar f=f\bmod R\) the factor of \(Q\), and
\(t:A^\vee\to H^2(G,k)\), \(t(\lambda)=[\lambda\bar f]\), the row map of
\(Q\), injective by Lemma~\ref{simstr:central-elementary-full-kernel};
put \(S=\im t\) and \(c=\dim\ker\mu_S\), so that
\(\dim\Dk(Q)=ra-c\).

\begin{lemma}[The action relation]
\label{eqr:action-relation}
For all \(g,h,l\in G\),
\begin{equation}
 D(\chi f)(g,h,l)=-j\,\alpha_g\bigl(\bar f(h,l)\bigr).
 \label{eqr:literal-relation}
\end{equation}
Hence, if \(\alpha=\sum_iv_i\otimes\lambda_i\), the tensor
\(\sum_iv_i\otimes t(\lambda_i)\) lies in \(\ker\mu_S\). If \(K\) is not
central, this tensor is nonzero, \(c\ge1\) and \(\dim\Dk(Q)\le ra-1\).
\end{lemma}

\begin{proof}
Apply \(\chi\) to the twisted cocycle identity \eqref{capall:d2-cocycle}:
\(D(\chi f)(g,h,l)=\chi\bigl(f(h,l)-\rho_gf(h,l)\bigr)\), which is
\eqref{eqr:literal-relation}. So \(j_*[\alpha\smile\bar f]=0\), that is,
\(\mu_S(\sum_iv_i\otimes t(\lambda_i))=0\). Injectivity of \(t\) makes the
tensor nonzero when \(\alpha\ne0\).
\end{proof}

\begin{lemma}[The connecting map]
\label{cap2:connecting}
The connecting map \(\delta_1:H^1(G,k)=V\to H^2(G,A^\vee)=H^2(G,k)\otimes A^\vee\)
of \eqref{cap2:dual-sequence} is
\begin{equation}
 \delta_1(u)=\beta u\otimes\tau-[\alpha\smile u],\qquad
 \delta_1(u)(a)=\tau(a)\,\beta u-\alpha(a)\wedge u .
 \label{cap2:connecting-formula}
\end{equation}
For odd \(p\) and \(\alpha\ne0\), \(\delta_1\) is injective when
\(\tau\ne0\), and when \(\tau=0\) and \(\alpha\) has rank at least two.
\end{lemma}

\begin{proof}
Lift \(u\) to the \(K^*\)-valued cochain \(b_u(g)=\tilde u(g)\chi\). Then
\(D_Gb_u(g,h)=gb_u(h)-b_u(g+h)+b_u(g)=i\bigl(c_u(g,h)\tau-\alpha_gu(h)\bigr)\),
since \(g\chi-\chi=-i(\alpha_g)\). This is
\eqref{cap2:connecting-formula}. If \(\tau\ne0\), the Bockstein component
of \(\delta_1(u)\) vanishes only for \(u=0\). If \(\tau=0\) and
\(\alpha=\sum_jv_j\otimes\lambda_j\) with independent \(\lambda_j\),
\(\delta_1(u)=0\) forces \(v_j\wedge u=0\) for all \(j\), and two independent
\(v_j\) force \(u=0\).
\end{proof}

\subsection{Decomposable rows and surviving multipliers}

\begin{lemma}
\label{capall:support}
Let \(S\le\beta V\oplus\Lambda^2V\), \(c=\dim\ker\mu_S\), and let \(D_S\) be
the span of the decomposable elements of \(S\cap\Lambda^2V\). There is a
subspace \(W\le V\) with \(D_S\le\Lambda^2W\) and \(\dim W\le c\), and
\((u\wedge V)\cap\Lambda^2W=0\) for every \(u\notin W\).
\end{lemma}

\begin{proof}
Choose a basis \(F_i=v_i\wedge w_i\) (\(1\le i\le d\)) of \(D_S\). The \(2d\)
tensors \(v_i\otimes F_i\), \(w_i\otimes F_i\) are independent and lie in
\(\ker\mu_S\), so \(2d\le c\); take \(W=\sum_i\langle v_i,w_i\rangle\). For
\(u\notin W\), extend a basis of \(W\) by \(u\): wedges involving \(u\) are
independent of \(\Lambda^2W\).
\end{proof}

\begin{lemma}
\label{capall:fixed-line}
In the setting of Section~\ref{cap2:section}, every element of \(E_3^{0,2}\)
for \(K\to E\to G\) with coefficients \(\T\), regarded as an invariant
alternating bicharacter \(B\) on \(K\), satisfies \(B(K,R)=0\), and so is
inflated from a unique alternating form \(\bar B\) on \(A\).
\end{lemma}

\begin{proof}
Since \(|K|\) is odd, Proposition~\ref{capall:d2-abelian} applies and gives
\([B^\sharp f]=0\). Let \(r_0\) generate \(R\). As \(B\) is alternating and
\(r_0\) has order \(p\), \(B(x,r_0)=j\,b(\bar x)\) for some \(b\in A^\vee\).
Evaluation at \(r_0\) is an equivariant coefficient map \(K^*\to k\), and it
sends \([B^\sharp f]\) to \([b\bar f]=t(b)\). Hence \(t(b)=0\), so \(b=0\).
\end{proof}

\begin{theorem}
\label{capall:noncentral-lift}
In the setting of Section~\ref{cap2:section}, let \(p\) be odd. If \(K\) is
not central in \(E\), then
\begin{equation}
 \dim\Dk(E)\le ra .
 \label{capall:inverse-image-loss}
\end{equation}
\end{theorem}

\begin{proof}
By Lemma~\ref{eqr:action-relation}, \(\alpha\ne0\) and \(c\ge1\). Only
\(d_2^{1,1}\) and \(d_3^{0,2}\) enter the base term of degree three. By
Lemma~\ref{capall:fixed-line} and the end of Appendix~\ref{capall:d2-subsection},
a surviving multiplier \(B\) is inflated from \(\bar B\) on \(A\) and
\begin{equation}
 d_{2,E}^{0,2}(B)=i_*z_B,\qquad z_B=d_{2,Q}^{0,2}(\bar B),\qquad
 z_B(a)=t\bigl(\bar B(a,\cdot\,)\bigr)\in S\quad(a\in A),
 \label{capall:multiplier-naturality}
\end{equation}
in \(H^2(G,A^\vee)=\Hom(A,H^2(G,k))\); indeed, by
\eqref{capall:d2-formula}, the column of \(-[\bar B^\sharp\bar f]\) at \(a\)
is the class of \(\bar B(a,\bar f)\). Injectivity of \(t\) gives \(\rank z_B=\rank\bar B\). Conversely, the
inflation \(B\) of any alternating form \(\bar B\) on \(A\) is invariant,
and by Proposition~\ref{capall:d2-abelian} and exactness of the cohomology
sequence of \eqref{cap2:dual-sequence},
\begin{equation}
 B\in E_3^{0,2}\iff i_*z_B=0\iff z_B=\delta_1(u)\ \text{for some }u\in V .
 \label{capall:connecting-preimage}
\end{equation}

\emph{Case 1: \(\delta_1\) injective.} Then \(B\mapsto u\) is a linear map
\(\psi:E_3^{0,2}\to V\), injective because \(t\) is; here all survivors are
inflated from the elementary group \(A\), so \(E_3^{0,2}\) is a \(k\)-space.
Choose \(W\) as in Lemma~\ref{capall:support}. For \(a\in\ker\tau\),
\eqref{cap2:connecting-formula} gives
\begin{equation}
 z_B(a)=-\alpha(a)\wedge u\in S\cap\Lambda^2V,
 \label{capall:decomposable-column}
\end{equation}
which is zero or decomposable, hence lies in \(\Lambda^2W\). If
\(u=\psi(B)\notin W\), every such column vanishes, so \(\bar B(a,\cdot)=0\)
for all \(a\) in \(\ker\tau\), of codimension at most one; an alternating
form of rank at most one is zero, so \(B=0\) and \(u=0\), a contradiction.
Hence \(\im\psi\le W\) and
\begin{equation}
 \dim E_3^{0,2}\le\dim W\le c .
 \label{capall:survivor-budget}
\end{equation}
Injectivity of \(\delta_1\) also makes \(i_*:H^1(G,A^\vee)\to H^1(G,K^*)\)
onto, so naturality for \(E\to Q\) gives
\begin{equation}
 \im d_{2,E}^{1,1}=\im d_{2,Q}^{1,1}=\Dk(Q),
 \label{capall:inherited-image}
\end{equation}
the last equality by Lemma~\ref{simstr:central-elementary-full-kernel}. The
image of \(d_3^{0,2}\) has dimension at most \(c\), so
\(\dim\Dk(E)\le\dim\Dk(Q)+c=ra\).

\emph{Case 2: \(\tau=0\) and \(\alpha=v\otimes\lambda\) of rank one.} By
Lemma~\ref{eqr:action-relation}, \(v\otimes t(\lambda)\in\ker\mu_S\). If
\(t(\lambda)=\beta w+F\), the symmetric component \(vw=0\) gives \(w=0\), and
\(v\wedge F=0\) gives \(t(\lambda)=v\wedge w'\ne0\). Then
\(v\otimes t(\lambda)\) and \(w'\otimes t(\lambda)\) are independent elements
of \(\ker\mu_S\), so \(c\ge2\). Now \(\delta_1(u)=-(v\wedge u)\otimes\lambda\)
has rank at most one, so by \eqref{capall:connecting-preimage} every
surviving \(\bar B\) has rank at most one and vanishes: \(E_3^{0,2}=0\).
Moreover \(\ker\delta_1=kv\), so the image of \(i_*\) in \(H^1(G,K^*)\) has
codimension at most one, and
\begin{equation}
 \dim\Dk(E)\le\dim\Dk(Q)+1=ra-c+1\le ra-1 .
 \label{capall:rank-one-loss}
\end{equation}
By Lemma~\ref{cap2:connecting}, the two cases are exhaustive.
\end{proof}

\begin{theorem}[Full-row loss]
\label{capall:full-row-gap}
Let \(p\) be odd, and let \(E\twoheadrightarrow C_p^r\) be a finite cover with
kernel \(K\) of order \(p^n\). Unless \(K=\Phi(E)\) is central and elementary,
\begin{equation}
 \dim\Dk(E)\le r(n-1).
 \label{capall:row-gap}
\end{equation}
\end{theorem}

\begin{proof}
The group \(E\) is a \(p\)-group. If \(K\not\le\Phi(E)\), a maximal subgroup
missing \(K\) maps onto \(G\) with kernel of order \(p^{n-1}\), and
\eqref{eqr:capacity} gives \eqref{capall:row-gap}. Otherwise \(K=\Phi(E)\);
we induct on \(n\). For \(n\le1\) there is nothing to prove, because \(K\) is
then central and elementary (a \(p\)-group acts trivially on a normal
subgroup of order \(p\)). For \(n\ge2\) take \(R\cong C_p\) in \(K\cap Z(E)\)
and \(Q=E/R\). If \(K/R=\Phi(Q)\) is not central elementary, induction gives
\(\dim\Dk(Q)\le r(n-2)\) and \eqref{eqr:budget} adds at most \(r\). If
\(A=K/R\) is central elementary, \(K\) is abelian by
Corollary~\ref{eqr:inverse-image}; if \(K\) is not central,
Theorem~\ref{capall:noncentral-lift} gives \eqref{capall:row-gap} with
\(a=n-1\), and if \(K\) is central but not elementary,
Lemma~\ref{simstr:central-capacity-loss}(iii) does.
\end{proof}

The bound \eqref{capall:row-gap} is attained for \(n=2\) and every \(r\). Let
\(E=C_{p^3}\times C_p^{r-1}\to C_p^r\) reduce the first coordinate, so that
\(K=\Phi(E)\cong C_{p^2}\) is central. The quotient \(C_{p^2}\times C_p^{r-1}\)
of \(E\) has the single row \(\beta u_1\) and kills the \(r\) classes
\(u_au_1\) by Lemma~\ref{simstr:central-elementary-full-kernel}, and
Lemma~\ref{simstr:central-capacity-loss}(iii) gives \(\dim\Dk(E)\le r\); so
\(\dim\Dk(E)=r=r(n-1)\).
\section{All minima at odd primes}
\label{hqm:section}

Let \(p\) be odd and \(m=m_r\). We combine the full-row loss with the
inflation kernel of central elementary covers.

\begin{theorem}[All minima]
\label{capall:all-minima}
Let \(p\) be odd and \(r\ge1\).
\begin{enumerate}[label=\textup{(\roman*)}]
\item Every finite cover \(\pi:E\twoheadrightarrow G\) killing
\(H^3(G,\T)\) with \(|\ker\pi|=p^m\) has \(\ker\pi=\Phi(E)\le Z(E)\) and
\(\ker\pi\cong C_p^m\); the group \(E\) has class at most two and exponent
\(p^2\).
\item Up to isomorphism of extensions over the identity of \(G\), with
arbitrary identification of kernels, these covers correspond bijectively to
the \(m\)-dimensional subspaces \(S\le\beta V\oplus\Lambda^2V\) for which
\(\mu_S\) is onto, by \(E\mapsto\im t_f\). Equivalently, with \(t=m-r\), to
the pairs \((W,a)\), with \(W\le\Lambda^2V\) of dimension \(t\) and
\(a:V\to\Lambda^2V/W\) linear, for which
\begin{equation}
 \overline\Psi_{W,a}:\Lambda^2V\longrightarrow\Lambda^3V/(V\wedge W),\qquad
 u\wedge v\longmapsto u\wedge a(v)-v\wedge a(u),
 \label{simstr:quotient-cubic-criterion}
\end{equation}
is onto.
\item For such \(S\) with basis represented by normalized cocycles
\(f_1,\ldots,f_m\), the group \(E_S=k^m\times G\) with
\((a,g)(b,h)=(a+b+f(g,h),g+h)\) is a minimum, and every normalized cocycle
representing a class of \(H^3(G,\T)\) has a normalized primitive on
\(E_S\).
\end{enumerate}
\end{theorem}

\begin{proof}
(i) The minimum is \(p^m\) by Theorem~\ref{simall:whole-ordinary-minimum},
and \(b_r>r(m-1)\), so Theorem~\ref{capall:full-row-gap} makes \(K=\ker\pi\)
central elementary and equal to \(\Phi(E)\). As \(K\) and \(G\) have
exponent \(p\), \(E\) has class at most two and exponent at most \(p^2\). If
it had exponent \(p\), a lift of \(0\ne g\in G\) would generate a subgroup
mapping isomorphically onto \(\langle g\rangle\); for \(u\in V\) with
\(u(g)=1\), the class \(j_*(u\smile\beta u)\) restricts to a generator of
\(H^3(\langle g\rangle,\T)\) and so could not inflate to zero.

(ii) By Lemma~\ref{simstr:central-elementary-full-kernel}, \(t_f\) is
injective and \(\Dk(E)=\im\mu_S\) for \(S=\im t_f\); so \(E\) kills
\(H^3(G,\T)\) exactly when \(\mu_S\) is onto. Two central extensions of \(G\)
by \(k^m\) with factors \(f,f'\) are isomorphic over the identity of \(G\)
exactly when \(f'=\Gamma f-Db\) for some \(\Gamma\in\GL_m(k)\) and normalized
\(b:G\to k^m\), the isomorphism being \((a,g)\mapsto(\Gamma a+b(g),g)\)
\cite[Chapter~IV, \S3]{Brown}; for independent rows this means
\(\im t_f=\im t_{f'}\). Conversely, for \(S\) as in (ii), the transgression
of \(E_S\) is injective, so every character of \(E_S\) vanishes on the
kernel, which is therefore \(\Phi(E_S)\); and \(E_S\) kills \(H^3(G,\T)\).

For the second description, let \(X\) be the projection of \(S\) to
\(\beta V\cong V\). The quadratic part of \(\im\mu_S\) is \(VX\), and if
\(X\ne V\) it misses \(\Sym^2(V/X)\ne0\); so \(X=V\),
\(W=S\cap\Lambda^2V\) has dimension \(t\), and the fibres of
\(S\to\beta V\) define \(a\). For a linear lift \(A:V\to\Lambda^2V\) of
\(a\), \(S=\{\beta v+A(v)+w\}\). The kernel of the quadratic projection of
\(V\otimes S\) is spanned by \(u\otimes(\beta v+A(v))-v\otimes(\beta u+A(u))\)
and \(V\otimes W\), with cubic images \(u\wedge A(v)-v\wedge A(u)\) and
\(V\wedge W\). So \(\mu_S\) is onto exactly when
\eqref{simstr:quotient-cubic-criterion} is; changing \(A\) by a map into
\(W\) changes the expression by an element of \(V\wedge W\).

(iii) This is the converse in (ii), with
Lemma~\ref{singleea:row-completion} for the primitives.
\end{proof}

\begin{example}[Ranks two and three]
\label{simstr:low-rank-minima}
For \(r\le5\), \(t=0\), so a fixed-base minimum is the same as a linear map
\(a:V\to\Lambda^2V\) for which
\(\Psi_a:u\wedge v\mapsto u\wedge a(v)-v\wedge a(u)\) maps \(\Lambda^2V\) onto
\(\Lambda^3V\), the rows being \(\beta v+a(v)\). For \(r=2\) the condition is
empty: there are \(p^2\) fixed-base minima, among them
\(C_{p^2}\times C_{p^2}\) (\(a=0\)), and the others are nonabelian. For
\(r=3\), \(\Lambda^3V\) is a line, and \(a\mapsto\Psi_a\) is a linear map from
the nine-dimensional \(\Hom(V,\Lambda^2V)\) onto the three-dimensional
\(\Hom(\Lambda^2V,\Lambda^3V)\): the map with \(a(u_2)=u_2\wedge u_3\) and
\(a(u_1)=a(u_3)=0\) sends \(u_1\wedge u_2\) to \(u_1\wedge u_2\wedge u_3\) and
the other two basis vectors to zero, and similarly for the other
coordinates. So there are exactly \(p^9-p^6\) fixed-base minima for \(r=3\).
\end{example}

\begin{remark}
\label{simstr:many-central-minima}
The minimum is far from unique. For \(r\ge6\) put \(M=\binom r2=\dim\Lambda^2V\)
and \(t=m-r\). The proof of Lemma~\ref{simall:full-cubic-image} shows that at
least \((79/162)p^{mM}\) tuples \((A_1,\ldots,A_m)\) are good. A good tuple
gives the rows \(\beta u_a+A_a\) (\(a\le r\)) and \(A_i\) (\(i>r\)), and each
good \(S\) arises from exactly \(p^{rt}|\GL_t(k)|\) tuples (an ordered basis of
\(W\) and the head lifts in \(A(u_a)+W\)). So there are at least
\((79/162)\,p^{mM-rt}/|\GL_t(k)|\) fixed-base minima, and at least this
number divided by \(|\GL_r(k)|\) isomorphism types of total groups, since
the kernel \(\Phi(E)\) is characteristic.
For \(r=4,5\), where \(t=0\) and a tuple is the same as a row space, the
same proof gives at least \((5/18)p^{rM}\) fixed-base minima; for \(r=2,3\)
see Example~\ref{simstr:low-rank-minima}, and for \(r=1\) the minimum
\(C_{p^2}\to C_p\) is unique.
\end{remark}

\begin{corollary}[Dimension-sharp partial targets]
\label{capall:partial}
Let \(p\) be odd, \(0\ne U\le H^3(C_p^r,\T)\) and \(n=\lceil\dim U/r\rceil\). If some cover
with kernel of order \(p^n\) kills \(U\), then every such cover is a minimum
for \(U\) and has central elementary Frattini kernel, and the fixed-base
classes of these covers are the \(n\)-dimensional
\(S\le\beta V\oplus\Lambda^2V\) with \(U\le\im\mu_S\).
\end{corollary}

\begin{proof}
By Corollary~\ref{dpc:whole-elementary-lower-bound}, \(p^n\) divides every
killing kernel order. A killing cover with kernel of order \(p^n\) has
\(\dim\Dk(E)\ge\dim U>r(n-1)\), so Theorem~\ref{capall:full-row-gap} makes
its kernel central elementary Frattini, and the classification is that of
Theorem~\ref{capall:all-minima}(ii).
\end{proof}

\subsection{Quotients of a minimum}

\begin{lemma}[Strict defect]
\label{hqm:defect}
Let \(\mu:V\otimes S\twoheadrightarrow H\) be a surjection of
finite-dimensional vector spaces over a field, \(\dim V=r\ge1\), with
\(\delta=\dim\ker\mu<r\), and put \(L(Y)=\mu(V\otimes Y)\) for \(Y\le S\). Then
\(\max\{0,r\dim Y-\delta\}\le\dim L(Y)\le r\dim Y\), the map \(Y\mapsto L(Y)\)
preserves sums and reflects inclusions, and
\begin{equation}
 0\le\dim\frac{L(Y_1)\cap L(Y_2)}{L(Y_1\cap Y_2)}\le\delta .
 \label{hqm:meet-defect}
\end{equation}
\end{lemma}

\begin{proof}
The kernel of \(\mu\) on \(V\otimes Y\) has dimension at most \(\delta\). If
\(L(Y_1)\le L(Y_2)\) but \(Y_1\not\le Y_2\), then
\(\dim L(Y_2)=\dim L(Y_1+Y_2)\ge r(\dim Y_2+1)-\delta>r\dim Y_2\), which is
absurd. For \eqref{hqm:meet-defect} put \(Z=\ker\mu\) and
\(X_i=V\otimes Y_i\); since tensoring with \(V\) preserves sums and
intersections, the quotient has dimension
\(\dim(Z\cap(X_1+X_2))-\dim(Z\cap X_1)-\dim(Z\cap X_2)+\dim(Z\cap X_1\cap X_2)\),
which lies between \(0\) and \(\dim(Z\cap(X_1+X_2))\le\delta\).
\end{proof}

\begin{corollary}[Heredity]
\label{hqm:heredity}
Let \(E\to G\) be a minimum killing \(H^3(G,\T)\), with kernel \(K\cong k^m\),
factor \(f\) and \(S=\im t_f\), and put \(\delta=rm-b_r\), so
\(0\le\delta<r\). For \(N\le K\) put \(d_N=m-\dim N\) and
\(\mathcal L_N=\Dk(E/N)\). Then \(\mathcal L_N=\mu_S(V\otimes t_f(\Ann N))\),
\[
 \begin{gathered}
 \max\{0,rd_N-\delta\}\le\dim\mathcal L_N\le rd_N,\\
 \efin(G,\mathcal L_N)=\eab(G,\mathcal L_N)=\ecent(G,\mathcal L_N)
 =\eea(G,\mathcal L_N)=p^{d_N},
 \end{gathered}
\]
so \(E/N\) is a minimum for its own inflation kernel against arbitrary
finite competitors. The map \(N\mapsto\mathcal L_N\) is an order-reversing
embedding, \(\mathcal L_{N_1\cap N_2}=\mathcal L_{N_1}+\mathcal L_{N_2}\), and
\(\dim\bigl((\mathcal L_{N_1}\cap\mathcal L_{N_2})/\mathcal L_{N_1+N_2}\bigr)\le\delta\).
\end{corollary}

\begin{proof}
By Theorem~\ref{capall:all-minima}, \(K\) is central elementary Frattini,
hence so is \(K/N\) in \(E/N\), with factor \(f\bmod N\) and row space
\(t_f(\Ann N)\) of dimension \(d_N\).
Lemma~\ref{simstr:central-elementary-full-kernel} gives the formula for
\(\mathcal L_N\), and Lemma~\ref{hqm:defect} the bounds. If \(d_N=0\), then
\(\mathcal L_N=0\). If \(d_N\ge1\), the bounds give
\(\lceil\dim\mathcal L_N/r\rceil=d_N\), so by
Corollary~\ref{dpc:whole-elementary-lower-bound} every kernel killing
\(\mathcal L_N\) has order divisible by \(p^{d_N}=|K/N|\), and \(E/N\) attains
this order with a central elementary kernel. The lattice
statements follow from Lemma~\ref{hqm:defect}, since
\(\Ann(N_1\cap N_2)=\Ann N_1+\Ann N_2\) and
\(\Ann(N_1+N_2)=\Ann N_1\cap\Ann N_2\).
\end{proof}

\begin{remark}
\label{hqm:boundaries}
(1) \(\delta=0\) exactly when \(r\equiv\pm1\pmod6\); then
\(N\mapsto\mathcal L_N\) is an anti-isomorphism onto a sublattice. The bound
\(\delta<r\) is needed: on \(S=k^2\), \(\mu(v\otimes e_1)=\mu(v\otimes e_2)=v\)
identifies the two coordinate lines.

(2) Two examples in rank two. For \(G=C_p^2\) and the minimum
\(C_{p^2}\times C_{p^2}\), whose rows are \(\beta u_1,\beta u_2\), the two
coordinate quotients, by the coordinate lines \(N_1,N_2\) of the kernel, have
\(\mathcal L_{N_1}=\mu_S(V\otimes\beta u_2)=\langle u_1u_2,u_2^2\rangle\) and
\(\mathcal L_{N_2}=\langle u_1^2,u_1u_2\rangle\), while
\(\mathcal L_{N_1+N_2}=0\): the intersection defect is \(1=\delta\). The rows
\((\beta u_1+u_1\wedge u_2,\beta u_2)\) give a nonabelian minimum with the
same identified kernel and the same \(\mathcal L_N\) for every \(N\),
because \(\Lambda^3V=0\); so the quotient kernels do not determine the
cover.
\end{remark}
\section{The prime two}
\label{two:section}

In this section \(p=2\), \(k=\F_2\), \(j(1)=1/2\), and \(x_1,\ldots,x_r\) are
the coordinate characters of \(G=k^r\). Then
\(P=H^*(G,k)=k[x_1,\ldots,x_r]\) \cite[\S3.5]{BensonI}, and the Bockstein
\(\Sq^1\) of \(0\to k\to\Z/4\to k\to0\) is the derivation with
\(\Sq^1x=x^2\) for \(x\in V\) \cite[Chapter~II, \S2]{AdemMilgram}. Two
features of the odd-prime argument fail: the cup square of a degree-one class
does not vanish, so the source map does not respect a splitting of the target
into a quadratic and a cubic part; and an invariant alternating bicharacter
need not be the commutator of an invariant bilinear form, so the proof of
Lemma~\ref{capall:fixed-line} does not apply. The cost formula and the
rigidity of minima nevertheless hold.

The following were proved for every prime and are used below:
Theorem~\ref{dpc:p-group-capacity}, Lemmas~\ref{simstr:minimum-frattini},
\ref{simstr:central-capacity-loss} and~\ref{simstr:central-elementary-full-kernel},
Corollary~\ref{eqr:inverse-image}, Lemma~\ref{eqr:budget-lemma}, the setting
of Section~\ref{cap2:section}, Lemma~\ref{eqr:action-relation}, the first
formula in \eqref{cap2:connecting-formula} (in which \(\beta u=u^2\) and the
cup product is the product of \(P\)), and
Proposition~\ref{capall:d2-abelian}.

\subsection{The target and the source map}

\begin{lemma}
\label{two:target}
The map \(j_*:H^3(G,k)=P_3\to H^3(G,\T)\) is onto, with kernel
\(\Sq^1P_2\). Hence \(H^3(G,\T)\cong Q_r:=P_3/\Sq^1P_2\), of dimension \(b_r\),
with basis the classes of \(x_a^3\), \(x_a^2x_b\) \((a<b)\) and \(x_ax_bx_c\)
\((a<b<c)\); and \(x_a^2x_b\equiv x_ax_b^2\) modulo \(\Sq^1P_2\).
\end{lemma}

\begin{proof}
By Lemma~\ref{simact:elementary-ordinary-basis}, \(H^3(G,\T)\) has exponent
two, so the sequence \(0\to k\xrightarrow{j}\T\xrightarrow{2}\T\to0\) shows
that \(j_*\) is onto. The integral cohomology \(H^n(G,\Z)\) is elementary for
\(n\ge2\) (universal coefficients and the K\"unneth formula), and the
connecting map \(\delta:H^3(G,\T)\to H^4(G,\Z)\) of
\(0\to\Z\to\mathbb R\to\T\to0\) is an isomorphism. Comparing with
\(0\to\Z\xrightarrow2\Z\to k\to0\) gives \(\delta j_*=\widetilde\beta\), the
integral Bockstein; reduction \(H^4(G,\Z)\to H^4(G,k)\) is injective and
carries \(\widetilde\beta\) to \(\Sq^1\). So
\(\ker j_*=\ker(\Sq^1|_{P_3})\). The complex \((P,\Sq^1)\) is the tensor
product of the complexes \((k[x_a],\Sq^1)\), with \(\Sq^1x_a^n=nx_a^{n+1}\),
each with homology \(k\) in degree zero; so
\(\ker(\Sq^1|_{P_3})=\Sq^1P_2\) and \(\ker(\Sq^1|_{P_2})=\Sq^1P_1\), of
dimension \(r\). Hence \(\dim Q_r=\binom{r+2}3-\binom{r+1}2+r=b_r\), and the
relations \(\Sq^1(x_ax_b)=x_a^2x_b+x_ax_b^2\) give the basis.
\end{proof}

For \(u\in V\) and \(s\in P_2\) write \([us]\in Q_r\) for the class of \(us\),
so \([us]=j_*[u\smile s]\), and for \(S\le P_2\) put
\begin{equation}
 \mu_S:V\otimes S\longrightarrow Q_r,\qquad u\otimes s\longmapsto[us].
 \label{two:source-map}
\end{equation}
By Lemma~\ref{simstr:central-elementary-full-kernel}, a central elementary
Frattini cover with row space \(S\) has \(\Dk(E)=\im\mu_S\); and for any
basis \(s_1,\ldots,s_m\) of \(S\) represented by normalized cocycles \(f_i\),
the group \(E_S=k^m\times G\) with \((a,g)(b,h)=(a+b+f(g,h),g+h)\) has
\(\ker(E_S\to G)=\Phi(E_S)\) (the transgression is injective) and
\(\Dk(E_S)=\im\mu_S\). Unlike the odd-prime map, \(\mu_S\) mixes the two
kinds of rows: the product row \(x_1x_2\) gives
\([x_1\cdot x_1x_2]=[x_2\cdot x_1^2]\).

\subsection{The cost at two}

\begin{table}[ht]
\centering
\small
\renewcommand{\arraystretch}{1.15}
\begin{tabular}{@{}r r p{0.78\textwidth}@{}}
\(r\)&\(m_r\)&\((A_1,\ldots,A_{m_r})\)\\ \hline
1&1&\(0\)\\
2&2&\(0\), \(0\)\\
3&3&\(x_{1}x_{2}\), \(0\), \(0\)\\
4&4&\(x_{3}x_{4}\), \(0\), \(x_{1}x_{3}\), \(x_{2}x_{4}\)\\
5&5&\(x_{1}x_{5}+x_{3}x_{5}\), \(x_{3}x_{5}\), \(x_{1}x_{3}+x_{2}x_{4}\), \(0\), \(x_{2}x_{5}+x_{3}x_{4}\)\\
6&7&\(x_{3}x_{6}\), \(x_{1}x_{3}\), \(x_{1}x_{6}+x_{4}x_{5}\), \(x_{1}x_{2}+x_{2}x_{5}\), \(x_{2}x_{4}+x_{4}x_{5}\), \(x_{1}x_{6}+x_{2}x_{4}\), \(x_{2}x_{5}+x_{2}x_{6}\)\\
7&9&\(x_{5}x_{7}\), \(x_{5}x_{7}\), \(x_{2}x_{6}\), \(x_{1}x_{6}+x_{4}x_{6}\), \(x_{2}x_{3}\), \(x_{1}x_{5}+x_{4}x_{7}\), \(x_{2}x_{7}+x_{4}x_{6}\), \(x_{2}x_{4}+x_{3}x_{5}\), \(x_{1}x_{3}+x_{6}x_{7}\)\\
\end{tabular}
\caption{Rows \(s_j=x_j^2+A_j\) \((j\le r)\) and \(s_j=A_j\)
\((r<j\le m_r)\) with \(V\cdot S+\Sq^1P_2=P_3\). For each \(r\) this is
proved by the explicit substitutions in
Appendix~\ref{two:small-rank-appendix}.}
\label{two:table}
\end{table}

\begin{lemma}
\label{two:rows}
For every \(r\ge1\) there is a subspace \(S\le P_2\) of dimension \(m_r\)
with \(V\cdot S+\Sq^1P_2=P_3\), that is, with \(\mu_S\) onto.
\end{lemma}

\begin{proof}
For \(r\le7\), Appendix~\ref{two:small-rank-appendix} proves that the rows
of Table~\ref{two:table} have the required spanning property.

Let \(r\ge8\). If \(\mu_S\) is onto then \(r\dim S\ge b_r>r(m_r-1)\), so it
suffices to find \(m_r\) rows \(s_j\) with
\(\sum_jV\cdot s_j+\Sq^1P_2=P_3\); such rows are independent. For
\(\varphi\in Q_r^*\) define \(L_\varphi:P_2\to V^*\) by
\(L_\varphi(s)(u)=\varphi[us]\), let \(\nu(\varphi)\) be its rank, and
\(V_\varphi=(\im L_\varphi)^\perp\le V\). The ideal generated by
\(V_\varphi\) is stable under \(\Sq^1\), and \(P/(V_\varphi)\) is the
polynomial ring on \(V/V_\varphi\); so \(\varphi\) factors through
\(P_3/(V_\varphi P_2+\Sq^1P_2)\cong Q(V/V_\varphi)\), of dimension
\(b_{\nu(\varphi)}\). In the same way, for \(U\le V\) of dimension \(\ell\),
\((U\cdot P_2+\Sq^1P_2)/\Sq^1P_2\) has codimension \(b_{r-\ell}\) in \(Q_r\).
Also \(\nu(\varphi)\ge1\) when \(\varphi\ne0\), since \(V\cdot P_2=P_3\).
Counting \(V_\varphi\) first, at most \(\gauss r\nu_2(2^{b_\nu}-1)\) forms
\(\varphi\ne0\) have \(\nu(\varphi)=\nu\), and
\(\gauss r\nu_2\le4\cdot2^{\nu(r-\nu)}\) because
\(\prod_{i\ge1}(1-2^{-i})\ge\frac12(1-\sum_{i\ge2}2^{-i})=\frac14\).

Choose \(s_1,s_2,\ldots\) independently and uniformly in \(P_2\). For fixed
\(\varphi\), the event that \(\varphi[us_j]=0\) for all \(u\in V\) and all
\(j\le d\) has probability \(2^{-d\nu(\varphi)}\).

\emph{Ranks with \(rm_r>b_r\).} Put \(d=m_r\) and
\(\delta=rd-b_r\). The probability that
\(\mu_{\langle s_1,\ldots,s_d\rangle}\) is not onto is at most
\[
 \sum_{\nu=1}^r\gauss r\nu_2(2^{b_\nu}-1)2^{-d\nu}
 \le2^{-(rm_r-b_r)}+4\sum_{\nu=1}^{r-1}2^{-E_\nu},\qquad
 E_\nu=d\nu-b_\nu-\nu(r-\nu).
\]
Let \(r\in\{8,9,10\}\). Here \(E_1=d-r\), and
\(E_\nu=-\nu^3/6+\nu^2+(d-r-\tfrac56)\nu\) is concave on \([2,r-1]\), since
\(E_\nu^{\prime\prime}=2-\nu\le0\). Its endpoint values are
\(E_2=2(d-r)+1\) and \(E_{r-1}=(r-1)(d-1)-b_{r-1}\), equal to \(9,13,17\)
and \(14,20,24\) for \(r=8,9,10\); so \(E_\nu\ge E_2\) for
\(2\le\nu\le r-1\), and the bound above is less than
\[
 2^{-\delta}+4\cdot2^{-(d-r)}+4(r-2)2^{-[2(d-r)+1]}.
\]
The resulting values are
\[
 \begin{array}{c|rrrr|c}
 r&d&\delta&E_1&\min(E_2,E_{r-1})&\text{upper bound}\\ \hline
 8&12&4&4&9&23/64\\
 9&15&6&6&13&167/2048\\
 10&18&5&8&17&193/4096
 \end{array}
\]
all less than one. For \(r\ge12\), one has \(6m_r-r^2-5\ge1\), so
\(\delta=r(6m_r-r^2-5)/6\ge r/6\ge2\). Since \(d\ge(r^2+5)/6\),
\(E_\nu\ge\nu(r-\nu)(r+\nu-6)/6\ge(r-1)(r-5)/6\)
for \(1\le\nu\le r-1\), and the bound is at most
\(\frac14+4(r-1)2^{-(r-1)(r-5)/6}\). The second term decreases for
\(r\ge12\), consecutive values having ratio \(\frac r{r-1}2^{-(2r-5)/6}<1\),
so the bound is at most \(\frac14+44\cdot2^{-77/6}<1\).

\emph{Ranks with \(rm_r=b_r\)}, that is, \(r\equiv\pm1\pmod6\), so
\(r\ge11\). Put \(d=m_r\), take the first \(d-1\) rows, and let
\(W=\sum_{j<d}V\cdot s_j+\Sq^1P_2\), viewed in \(Q_r\). Consider the events
\begin{enumerate}[label=\textup{(\Alph*)}]
\item the map \(V^{d-1}\to Q_r\), \((u_j)\mapsto\sum_j[u_js_j]\), is
injective;
\item \([u\cdot P_2]+W=Q_r\) for every \(u\ne0\) in \(V\).
\end{enumerate}
If both hold, then \(\dim Q_r/W=r\), and for each \(u\ne0\) the map
\(s\mapsto[us]+W\) is onto \(Q_r/W\); a uniform \(s\) has \([us]\in W\) with
probability \(2^{-r}\), so, as \((2^r-1)2^{-r}<1\), some \(s_d\) has
\([us_d]\notin W\) for all \(u\ne0\). Then \(V^d\to Q_r\) is injective, hence
bijective as \(rd=b_r\), and \(S=\langle s_1,\ldots,s_d\rangle\) works.

For (A), fix \((u_j)\ne0\) spanning an \(\ell\)-dimensional \(U\le V\). Then
\(\sum_ju_js_j\) is uniform in \(U\cdot P_2\), whose image in \(Q_r\) has
codimension \(b_{r-\ell}\). Hence
\[
 \Pr(\text{(A) fails})\le\sum_{\ell=1}^r\gauss r\ell_2
   2^{\ell(d-1)-(b_r-b_{r-\ell})}
 \le2^{-r}+2(r-1)2^{-(r-1)(r-5)/6}.
\]
Here the term \(\ell=r\) is \(2^{-r}\), and for \(1\le\ell\le r-1\), with
\(d=b_r/r\),
\(\ell(r-\ell)+\ell(d-1)-b_r+b_{r-\ell}=-\ell\bigl((r-\ell)(2r-\ell-6)/6+1\bigr)\),
while \(\ell(r-\ell)\ge r-1\) and \(2r-\ell-6\ge r-5\).

If (B) fails, some \(\varphi\ne0\) has \(\varphi(W)=0\) and \(V_\varphi\ne0\),
so \(\nu(\varphi)\le r-1\); for fixed \(\varphi\), \(\varphi(W)=0\) has
probability \(2^{-(d-1)\nu(\varphi)}\). Hence
\(\Pr(\text{(B) fails})\le\sum_{\nu=1}^{r-1}\gauss r\nu_2
(2^{b_\nu}-1)2^{-(d-1)\nu}\). The term \(\nu=1\) is less than
\(2^{r-d+1}\). For \(2\le\nu\le r-1\) the exponent of the bound
\(4\cdot2^{\nu(r-\nu)+b_\nu-(d-1)\nu}\) is \(\nu-F(\nu)/6\), where
\(F(\nu)=\nu(r-\nu)(r+\nu-6)\) is concave on \([2,r-1]\) with
\(F(r-1)-F(2)=3(r-3)>0\), so its minimum there is \(F(2)=2(r-2)(r-4)\); these
terms contribute at most \(4(r-2)2^{r-1-(r-2)(r-4)/3}\). With
\(d=(r^2+5)/6\), the four quantities \(2^{-r}\),
\(2(r-1)2^{-(r-1)(r-5)/6}\), \(2^{r-d+1}\) and
\(4(r-2)2^{r-1-(r-2)(r-4)/3}\) decrease for \(r\ge11\): the ratios of
consecutive values are \(\frac12\), \(\frac r{r-1}2^{-(2r-5)/6}\),
\(2^{-(2r-5)/6}\) and \(\frac{r-1}{r-2}2^{-(2r-8)/3}\). At \(r=11\), where
\(d=21\), the bound for (A) is \(2^{-11}+20\cdot2^{-10}=41/2048\), and that
for (B) is less than \(2^{-9}+36\cdot2^{-11}=40/2048\). Their sum is less
than \(81/2048<1\).
\end{proof}

\begin{theorem}[The cost at two]
\label{two:value}
For every \(r\ge1\),
\(\efin\bigl(C_2^r,H^3(C_2^r,\T)\bigr)=\eab=\ecent=\eea=2^{m_r}\), and for
every \(S\) as in Lemma~\ref{two:rows} the central extension \(E_S\) attains
this value.
\end{theorem}

\begin{proof}
Corollary~\ref{dpc:whole-elementary-lower-bound} gives the lower bound, and
\(E_S\) kills \(H^3(G,\T)\) with central elementary kernel of order
\(2^{m_r}\). Such \(S\) exist by Lemma~\ref{two:rows}.
\end{proof}

\subsection{The full-row loss at two}

We use the setting of Section~\ref{cap2:section} with \(p=2\): \(K=\Phi(E)\) is
abelian, \(R=\langle r_0\rangle\le K\cap Z(E)\) has order two,
\(A=K/R=k^a\) is central in \(Q=E/R\), and \(\chi,\alpha,\tau,t,S,c\) are as
there, so that \(\dim\Dk(Q)=ra-c\). Either \(K\) is elementary and
\(\tau=0\), or \(K\cong C_4\times C_2^{a-1}\) and \(\tau\ne0\). In both cases
\(\Lambda^2K\) is elementary, so \(H^2(K,\T)=\Hom(\Lambda^2K,\T)\) and its
subquotient \(E_3^{0,2}\) are \(k\)-spaces. Under
\(H^2(G,A^\vee)\cong\Hom(A,P_2)\), \eqref{cap2:connecting-formula} reads
\begin{equation}
 \delta_1(u)(a)=\tau(a)u^2+\alpha(a)u .
 \label{two:delta}
\end{equation}

\begin{lemma}
\label{two:syzygy}
If \(\alpha=\sum_iv_i\otimes\lambda_i\), then
\(\sum_iv_i\,t(\lambda_i)=\Sq^1t(\tau)\) in \(P_3\). In particular, if \(K\)
is elementary but not central, then \(\alpha\) has rank at least two.
\end{lemma}

\begin{proof}
Identify \(\tfrac14\Z/\Z\) with \(\Z/4\); then \(j\) becomes \(1\mapsto2\), and
\(\varphi=\chi\circ f\) is a \(\Z/4\)-valued cochain with
\(2\varphi=j(\tau\circ\bar f)\), so \(\varphi\) reduces to the cocycle
\(\tau\circ\bar f\), of class \(t(\tau)\). By \eqref{eqr:literal-relation},
\(D\varphi=j(\alpha\smile\bar f)\) up to sign, so by definition of the
Bockstein \(\Sq^1t(\tau)=[\alpha\smile\bar f]=\sum_iv_it(\lambda_i)\). If
\(K\) is elementary, \(\tau=0\); a rank-one \(\alpha=v\otimes\lambda\) would
give \(v\,t(\lambda)=0\) in the domain \(P\), contradicting injectivity of
\(t\).
\end{proof}

\begin{lemma}
\label{two:invariant}
Let \(B\) be a \(G\)-invariant alternating bicharacter on \(K\), and define
\(\theta\in A^\vee\) by \(B(x,r_0)=j\,\theta(\bar x)\).
\begin{enumerate}[label=\textup{(\roman*)}]
\item If \(\theta\ne0\), then \(\alpha=v\otimes\theta\) for some \(v\in V\).
\item If \(\theta=0\), then \(B\) is inflated from an alternating form
\(\bar B\) on \(A\), and \(B\in E_3^{0,2}\) if and only if
\(z_B:A\to P_2\), \(z_B(a)=t(\bar B(\cdot,a))\), lies in \(\delta_1(V)\);
here \(\bar B(\cdot,a)\in\Hom(A,\T[2])\) is read in \(A^\vee\) through \(j\).
\end{enumerate}
\end{lemma}

\begin{proof}
Write \(\rho_gx=x+\alpha_g(\bar x)r_0\). As \(B(r_0,r_0)=0\), invariance of
\(B\) under \(\rho_g\) says
\(\alpha_g(\bar x)\theta(\bar y)=\alpha_g(\bar y)\theta(\bar x)\) for all
\(x,y\); if \(\theta\ne0\), every \(\alpha_g\) is a multiple of \(\theta\).
If \(\theta=0\), then \(B(R,K)=0\). Let \(\bar\gamma\) be the triangular
bicharacter on \(A\) with \(\bar\gamma-\bar\gamma^t=\bar B\), and \(\gamma\)
its inflation; it is \(G\)-invariant because \(G\) acts trivially on \(A\).
By Proposition~\ref{capall:d2-abelian}, \(B\) survives exactly when
\([B^\sharp f]=0\) in \(H^2(G,K^*)\). Now \(B^\sharp f=i\circ\bar B(\bar f,\cdot)\),
and the class of \(\bar B(\bar f,\cdot)\) in \(\Hom(A,P_2)\) is \(z_B\); by
exactness of the cohomology sequence of \eqref{cap2:dual-sequence},
\(i_*z_B=0\) if and only if \(z_B\in\delta_1(V)\).
\end{proof}

\begin{lemma}
\label{two:connecting}
If \(K\) is not central, then \(\delta_1\) is injective unless
\(\alpha=u_0\otimes\tau\) with \(u_0\ne0\), in which case
\(\ker\delta_1=ku_0\).
\end{lemma}

\begin{proof}
If \(u\ne0\) and \(\delta_1(u)=0\), then \(u(\tau(a)u+\alpha(a))=0\) in the
domain \(P\), so \(\alpha=u\otimes\tau\). Conversely, if
\(\alpha=u_0\otimes\tau\) then \(\tau\ne0\), and \(\delta_1(u)(a)=\tau(a)u(u+u_0)\)
vanishes for all \(a\) exactly when \(u\in\{0,u_0\}\).
\end{proof}

\begin{proposition}
\label{two:noncentral}
In this setting, suppose that \(K\) is not central. Then
\(\dim\Dk(E)\le ra\), or else \(K\) is not elementary and \(K\cap Z(E)\)
contains a subgroup \(R'\) of order two with \(K/R'\) not elementary.
\end{proposition}

\begin{proof}
The cohomology sequence of \eqref{cap2:dual-sequence} gives an exact sequence
\(H^1(G,A^\vee)\to H^1(G,K^*)\to\ker\delta_1\to0\). By naturality, on the
image of the first map \(d_2^{1,1}\) agrees with that of \(A\to Q\to G\),
whose image is \(\Dk(Q)\). Hence
\begin{equation}
 \dim\Dk(E)\le ra-c+\dim\ker\delta_1+\dim E_3^{0,2},
 \label{two:budget}
\end{equation}
and \(c\ge1\) by Lemma~\ref{eqr:action-relation}.

\emph{Case 1: \(\alpha\) has rank at least two on \(\ker\tau\).} By
Lemma~\ref{two:syzygy} this includes every elementary \(K\). Then
\(\theta=0\) for every invariant \(B\) by Lemma~\ref{two:invariant}(i), and
\(\delta_1\) is injective by Lemma~\ref{two:connecting}. By
Lemma~\ref{two:invariant}(ii), \(B\mapsto u\) with \(z_B=\delta_1(u)\) is a
linear map \(\psi:E_3^{0,2}\to V\), injective because \(t\) is. Choose
\(a_1,a_2\in\ker\tau\) with \(m_1=\alpha(a_1)\), \(m_2=\alpha(a_2)\)
independent. For \(u\in\im\psi\), \eqref{two:delta} gives
\(um_i=z_B(a_i)\in S\), so
\(\kappa_u=m_2\otimes um_1+m_1\otimes um_2\in V\otimes S\) satisfies
\(\mu_S(\kappa_u)=2[m_1m_2u]=0\). The map \(u\mapsto\kappa_u\) is linear and
injective, as \(m_1,m_2\) are independent and \(P\) is a domain. So
\(\dim E_3^{0,2}\le c\), and \eqref{two:budget} gives \(\dim\Dk(E)\le ra\).

\emph{Case 2: \(K\) is not elementary and \(\ker\alpha\cap\ker\tau\ne0\).}
Choose \(a\ne0\) there and a lift \(x\in K\). Since \(2\chi(x)=j\tau(a)=0\)
and \(\chi\) is injective on \(R\ni2x\), \(2x=0\); since \(\alpha(a)=0\),
\(x\) is central. Put \(R'=\langle x\rangle\ne R\). An element \(y\in K\) of
order four has \(2y=r_0\notin R'\), so \(K/R'\) is not elementary.

\emph{Case 3: otherwise.} Then \(K\) is not elementary, \(\alpha\) is
injective on \(\ker\tau\) and of rank at most one there, so \(a\le2\). If
\(a=1\), then \(K\cong C_4\), \(H^2(K,\T)=0\) and \(\dim\ker\delta_1\le1\),
so \(\dim\Dk(E)\le r-c+1\le r\). If \(a=2\), then \(K\cong C_4\times C_2\),
\(H^2(K,\T)\cong k\), and \(\alpha=u_0\otimes\tau\) is excluded because
\(\ker\alpha\) would contain \(\ker\tau\ne0\); so \(\delta_1\) is injective
and \(\dim\Dk(E)\le2r-c+1\le2r\).
\end{proof}

\begin{theorem}[The full-row loss at two]
\label{two:full-row-gap}
Let \(E\twoheadrightarrow C_2^r\) be a finite cover whose kernel \(K\) has order
\(2^n\). Unless \(K=\Phi(E)\) is central and elementary,
\(\dim\Dk(E)\le r(n-1)\).
\end{theorem}

\begin{proof}
As in the proof of Theorem~\ref{capall:full-row-gap}, we may assume
\(K=\Phi(E)\), \(n\ge2\), and choose \(R\le K\cap Z(E)\) of order two. If
\(K/R\) is not central elementary, induction and \eqref{eqr:budget} give the
bound. Otherwise \(K\) is abelian by Corollary~\ref{eqr:inverse-image}. If
\(K\) is central and not elementary,
Lemma~\ref{simstr:central-capacity-loss}(iii) applies. If \(K\) is not
central, Proposition~\ref{two:noncentral} gives the bound or a subgroup
\(R'\) with \(K/R'=\Phi(E/R')\) not elementary; then induction applied to
\(E/R'\) and \eqref{eqr:budget} give it.
\end{proof}

\begin{corollary}[All minima at two]
\label{two:all-minima}
Every finite cover \(\pi:E\to C_2^r\) killing \(H^3(C_2^r,\T)\) with
\(|\ker\pi|=2^{m_r}\) has \(\ker\pi=\Phi(E)\le Z(E)\) and
\(\ker\pi\cong C_2^{m_r}\), and \(E\) has class at most two and exponent
four. Up to isomorphism of extensions over the identity of \(G\), these
minima correspond bijectively, by \(E\mapsto\im t_f\), to the
\(m_r\)-dimensional \(S\le P_2\) with \(V\cdot S+\Sq^1P_2=P_3\).
Corollaries~\ref{capall:partial} and~\ref{hqm:heredity} hold for \(p=2\),
with \(\beta V\oplus\Lambda^2V\) replaced by \(P_2\).
\end{corollary}

\begin{proof}
By Theorem~\ref{two:value} the minimum is \(2^{m_r}\), and
\(b_r>r(m_r-1)\), so Theorem~\ref{two:full-row-gap} makes the kernel central
elementary Frattini. Exponent two would make \(E\) elementary abelian and
\(\Phi(E)=1\). The classification is the central-extension argument of
Theorem~\ref{capall:all-minima}(ii), with Lemma~\ref{two:target}. The proofs
of Corollaries~\ref{capall:partial} and~\ref{hqm:heredity} use only the
capacity bound, \(\dim H^3(G,\T)=b_r\), the source formula, the full-row loss
and Lemma~\ref{hqm:defect}.
\end{proof}

\begin{remark}
\label{two:W-group}
The central extension of \(C_2^r\) whose rows span all of \(P_2\) is the
universal \(W\)-group \(W(r)\) of Adem, Karagueuzian and Min\'a\v{c}
\cite[\S2, the definition of \(W(I)\) after Definition~2.1, and
Remark~3.5]{AdemKaragueuzianMinac}, that is, the
\(2\)-covering group of \(C_2^r\) \cite[\S3.2]{EickOBrienEnumerating}. Every
central elementary Frattini cover is a quotient of it, determined by its row
space \cite[Lemma~3.3]{AdemKaragueuzianMinac}; in coordinates the rows are
the quadratic polynomials of the squaring map \(x\mapsto\hat x^{\,2}\)
\cite[Proposition~2.2]{PakianathanYalcinQuadratic}. So the minimal killers of
\(H^3(C_2^r,\T)\) are exactly the quotients \(W(r)/N\) with
\(|N|=2^{\binom{r+1}2-m_r}\) and \(V\cdot\Ann N+\Sq^1P_2=P_3\).
\end{remark}

\begin{example}[Rank two]
\label{two:rank-two}
Here \(m_2=2\), and of the seven planes in
\(P_2=\langle x_1^2,x_2^2,x_1x_2\rangle\) exactly four satisfy the criterion:
\(\langle x_1^2,x_2^2\rangle\), \(\langle x_1^2,x_2^2+x_1x_2\rangle\),
\(\langle x_2^2,x_1^2+x_1x_2\rangle\) and \(\langle x_1x_2,x_1^2+x_2^2\rangle\).
The first is \(C_4\times C_4\to C_2^2\) and the second \(C_4\rtimes C_4\).
The quaternion group \(Q_8\to C_2^2\), with the single row
\(x_1^2+x_1x_2+x_2^2\), kills \([x_1^3]\) and \([x_2^3]\).
\end{example}

\section{The cubic summand}
\label{t3:section}

Let \(p\) be odd. In the decomposition \eqref{intro:ordinary-target}, the
summand \(\Lambda^3V\) is spanned by the products \(j_*[u\smile v\smile w]\)
of three characters. These products generate the pure type-III summand
in the terminology of discrete gauge theory \cite{deWildPropitius}.
For the corresponding normal forms of 3-cocycles see
\cite[Propositions~3.14 and~3.17]{HLYYCrelle}, and for the alternating map on
\(H^3\) of a finite abelian group see \cite{DavydovSimmons}. We determine
the cost of killing this entire summand. Put
\[
 c_r=\dim\Lambda^3V=\binom r3,\qquad
 n_r=\left\lceil\frac{c_r}{r}\right\rceil=\left\lceil\frac{(r-1)(r-2)}6\right\rceil,
\]
and for \(S\le\Lambda^2V\) let \(V\wedge S\le\Lambda^3V\) be the span of the
\(u\wedge A\), \(u\in V\), \(A\in S\).

\subsection{Two exterior lemmas}

\begin{lemma}[Two forms on a five-dimensional space]
\label{t3:five}
Let \(V\) be a five-dimensional vector space over any field. For all
\(A,B\in\Lambda^2V\), \(V\wedge\langle A,B\rangle\ne\Lambda^3V\).
\end{lemma}

This is \cite[Theorem~10.1]{FrobergLofwalGeneric}, proved there by an
explicit linear relation among the ten products; we include a short
coordinate-free proof.

\begin{proof}
It suffices to find \(C\ne0\) in \(\Lambda^2V\) with \(C\wedge A=0=C\wedge B\):
then \(\omega\mapsto C\wedge\omega\in\Lambda^5V\) is a nonzero functional on
\(\Lambda^3V\) (the pairing \(\Lambda^2V\times\Lambda^3V\to\Lambda^5V\) is
perfect) vanishing on \(V\wedge\langle A,B\rangle\). Every two-form has rank
at most four, so \(A\in\Lambda^2Y_A\) and \(B\in\Lambda^2Y_B\) for
four-dimensional \(Y_A,Y_B\), and \(Y_A\cap Y_B\) contains a
three-dimensional \(Z\). The map \(\Lambda^2Z\to\Lambda^4Y_A\oplus\Lambda^4Y_B\),
\(C\mapsto(C\wedge A,C\wedge B)\), goes from a three-dimensional space to a
two-dimensional one, so it has a nonzero kernel.
\end{proof}

\begin{lemma}[A generic system of two-forms]
\label{t3:generic}
Let \(r\ge6\), and choose \(A_1,\ldots,A_{n_r}\in\Lambda^2V\) independently and
uniformly. Then \(V\wedge\langle A_1,\ldots,A_{n_r}\rangle=\Lambda^3V\) with
positive probability; any such tuple is linearly independent.
\end{lemma}

\begin{proof}
Write \(n=n_r\). The map \(\Xi_A:V^{\oplus n}\to\Lambda^3V\),
\((v_j)\mapsto\sum_jv_j\wedge A_j\), fails to be onto exactly when a nonzero
\(\varphi\in(\Lambda^3V)^*\) vanishes on its image, that is, when
\(L_\varphi(A_j)=0\) for all \(j\), in the notation of
Lemma~\ref{simall:essential-support}. Each \(L_\varphi(A_j)\) is uniform in
\(W_\varphi\), of dimension \(s\ge3\), so this has probability \(p^{-ns}\).
Counting forms by their essential support as in the proof of
Lemma~\ref{simall:full-cubic-image}, the failure probability is at most
\(\sum_{s=3}^{r}\gauss rs_p\frac{p^{\binom s3}-1}{p-1}p^{-ns}\). The term
\(s=r\) is at most \(p^{c_r-nr}/(p-1)\le\frac12\). For \(3\le s\le r-1\) the
term is less than \(\frac2{p-1}p^{-F_s}\), where \(F_s=ns-s(r-s)-\binom s3\).
Since \(F_s''=3-s\le0\) on \([3,r-1]\), \(F_s\) is bounded below by its smaller
endpoint value, and \(n\ge(r-1)(r-2)/6\) gives \(F_3\ge(r-3)(r-6)/2\) and
\(F_{r-1}\ge(r-1)(r-5)/3\). For \(r\ge9\) both are at least \(r-1\), and the
failure probability is at most \(\frac12+(r-3)3^{-(r-1)}<1\). For
\(r=6,7,8\) one has \(n=4,5,7\), \(c_r-nr=-4,0,0\), and
\((F_3,F_4,F_5)=(2,4,5)\), \((F_3,\ldots,F_6)=(2,4,5,4)\),
\((F_3,\ldots,F_7)=(5,8,10,10,7)\); the termwise bounds at \(p=3\) are
\(\frac1{162}+\frac19+\frac1{81}+\frac1{243}\),
\(\frac12+\frac19+\frac2{81}+\frac1{243}\) and at most \(\frac12+\frac5{243}\), all
less than one, and they decrease as \(p\) grows. A dependent good tuple would
give \(c_r\le r(n-1)<c_r\).
\end{proof}

For a field \(F\), \(V=F^r\) and \(A=(A_1,\ldots,A_t)\in(\Lambda^2V)^t\),
the multiplication map
\[
 \Xi_A:V^{\oplus t}\longrightarrow\Lambda^3V,\qquad
 (v_i)\longmapsto\sum_iv_i\wedge A_i,
\]
has \emph{maximal rank} if its rank is \(\min(rt,c_r)\).

\begin{corollary}[Maximal rank in degree three]
\label{t3:maximal-rank}
Let \(r\ge6\) and let \(F\) be a field of characteristic different from two.
If \(3\nmid r\), then for every \(t\ge1\) the tuples \(A\in(\Lambda^2V)^t\)
for which \(\Xi_A\) has maximal rank form a Zariski-open subset that
contains a tuple defined over the prime field of \(F\). If
\(3\mid r\), the same holds for every \(t\ge n_r\).
\end{corollary}

\begin{proof}
Maximal rank means that some maximal minor of the matrix of \(\Xi_A\) does not
vanish, an open condition given by polynomials with integer coefficients in
the coordinates of the \(A_i\). It therefore suffices to find one tuple over
the prime field of \(F\). If \(F\) has characteristic \(p>2\),
Lemma~\ref{t3:generic} gives \(A_1,\ldots,A_{n_r}\) over \(\F_p\) with
\(\Xi_A\) onto. If \(F\) has characteristic zero, lift such a tuple over
\(\F_3\) to integer coordinates: some \(c_r\times c_r\) minor of the integer
matrix is nonzero modulo three, hence nonzero, and the lifted tuple works
over \(\mathbb Q\). Adding arbitrary forms keeps \(\Xi_A\) onto, which settles
\(t\ge n_r\). If \(3\nmid r\), then \((r-1)(r-2)\) is divisible by six, so
\(rn_r=c_r\) and \(\Xi_A\) is bijective for \(t=n_r\); for \(t<n_r\) the first
\(t\) forms give an injective map.
\end{proof}

\begin{remark}
\label{t3:exterior-remark}
Fr\"oberg and L\"ofwall conjectured a formula for the Hilbert series of the
Lie algebra \(\eta_A\) attached to an exterior algebra modulo generic
quadratic forms; in degree three the conjecture says that \(\Xi_A\) has
maximal rank, since \(\dim(\eta_A)_3=\dim\ker\Xi_A\). They showed that the
conjecture fails for five variables and two or three forms, and proved it
for \(t\ge\binom r2-r^2/4\) by a general argument and, by the examples with
random relations tabulated in their Section~11, in the other cases with
\(r\le8\) and for \(r=9\) except in one case
\cite[Conjecture~10.4, Theorems~10.2 and~10.5 and \S11]{FrobergLofwalGeneric};
Lemma~\ref{t3:five} is the exception \(r=5\), \(t=2\). In the polynomial
ring, maximal rank of generic forms in the degree following their own is the
theorem of Hochster and Laksov \cite{HochsterLaksov}, and Fr\"oberg and
Lundqvist ask whether \(r=5\), \(t=2\) is the only exception to its exterior
analogue \cite[Question~5.2]{FrobergLundqvist}. Moreno-Socías and Snellman
conjecture the Hilbert series of generic ideals of the exterior algebra
\cite{MorenoSociasSnellman}, and Crispin Quiñonez, Lundqvist and Nenashev
study ideals generated by two generic quadrics there
\cite{CrispinLundqvistNenashev}. Corollary~\ref{t3:maximal-rank} answers the question for two-forms in
degree three when \(r\ge6\) and \(3\nmid r\), in every characteristic
different from two; for \(r=7,8\) maximal rank of generic forms is part of
\cite[Theorem~10.5]{FrobergLofwalGeneric}, and for \(r\ge10\) that theorem
covers only the range \(t\ge\binom r2-r^2/4\). For \(3\mid r\) the
corollary gives maximal rank for every
\(t\ge n_r\); the case \(t=\lfloor(r-1)(r-2)/6\rfloor\) with \(3\mid r\) is
Question~(5) of Section~\ref{further:section}.
\end{remark}

\subsection{The cost and the minima}

\begin{theorem}[The cubic summand]
\label{t3:cost}
Let \(p\) be odd and put \(t_r=0\) for \(r\le2\), \(t_r=1\) for \(r=3,4\),
\(t_r=3\) for \(r=5\), and \(t_r=n_r\) for \(r\ge6\). Then
\[
 \efin(C_p^r,\Lambda^3V)=\eab(C_p^r,\Lambda^3V)
 =\ecent(C_p^r,\Lambda^3V)=\eea(C_p^r,\Lambda^3V)=p^{t_r},
\]
and \(p^{t_r}\) divides the order of every finite kernel killing
\(\Lambda^3V\). For \(r\ge3\), \(r\ne5\), every cover attaining this order has
\(K=\Phi(E)\le Z(E)\) elementary of rank \(t_r\) and \(\Dk(E)=\Lambda^3V\)
exactly; over the identity of \(G\), these minima correspond bijectively to
the \(t_r\)-dimensional \(S\le\Lambda^2V\) with \(V\wedge S=\Lambda^3V\).
\end{theorem}

\begin{proof}
For \(r\le2\) the target is zero; let \(r\ge3\).

\emph{Lower bounds.} By Corollary~\ref{dpc:whole-elementary-lower-bound},
\(p^{n_r}\) divides every killing kernel order, and \(n_r=t_r\) for
\(r\ne5\). Let \(r=5\), where \(n_5=2\), and suppose \(F\to G\) kills
\(\Lambda^3V\) with \(v_p|\ker|\le2\). As in the proof of
Theorem~\ref{dpc:p-group-capacity}, \(F\) has a subgroup \(H\) mapping onto
\(G\) with kernel \(J\le\Phi(H)\), so \(J=\Phi(H)\), \(|J|=p^e\), \(e\le2\),
and \(H\) kills \(\Lambda^3V\). Capacity excludes \(e\le1\) since \(10>5e\).
If \(e=2\), then \(\dim\Dk(H)\ge10>5(e-1)\), so
Theorem~\ref{capall:full-row-gap} makes \(J\) central elementary, and
Lemma~\ref{simstr:central-elementary-full-kernel} gives \(\Dk(H)=\im\mu_S\)
for a two-dimensional \(S\le\beta V\oplus\Lambda^2V\). As
\(\dim(V\otimes S)=10=\dim\Lambda^3V\), the inclusion \(\Lambda^3V\le\im\mu_S\)
forces \(\im\mu_S=0\oplus\Lambda^3V\); for a row \(\beta v+A\) this gives
\(uv=0\) for all \(u\), so \(v=0\). Hence \(S\le\Lambda^2V\) and
\(V\wedge S=\Lambda^3V\), contradicting Lemma~\ref{t3:five}. So \(p^3\)
divides every killing kernel order when \(r=5\).

\emph{Upper bounds.} For a basis \(A_1,\ldots,A_n\) of \(S\le\Lambda^2V\), let
\(E_S=k^n\times G\) carry the ordered bilinear rows \(\widehat A_i\). By
Lemmas~\ref{simact:elementary-ordinary-basis}
and~\ref{singleea:row-completion}, \(E_S\) kills
\(V\wedge S=\{\sum_iu_i\wedge A_i\}\), with a primitive for every prescribed
representative, and its kernel is central elementary of order \(p^n\). It
remains to exhibit \(S\) with \(V\wedge S=\Lambda^3V\) and \(\dim S=t_r\):
\begin{itemize}
\item \(r=3\): \(S=\langle u_1\wedge u_2\rangle\).
\item \(r=4\): \(S=\langle u_1\wedge u_2+u_3\wedge u_4\rangle\); wedging with
a form of rank four is injective on \(V\), so \(V\wedge S\) is
four-dimensional.
\item \(r=5\): \(S=\langle u_1\wedge u_2+u_3\wedge u_4,\ u_1\wedge u_5,\
u_2\wedge u_5+u_3\wedge u_4\rangle\). Writing \(u_{abc}=u_a\wedge u_b\wedge u_c\),
the first form gives \(u_{134},u_{234},u_{123},u_{124}\) and
\(u_{125}+u_{345}\); the second gives \(\pm u_{125},\pm u_{135},\pm u_{145}\);
the third gives \(u_{125}+u_{134}\), \(u_{234}\), \(\pm u_{235}\), \(\pm u_{245}\)
and \(u_{345}\). These span \(\Lambda^3V\) over every field.
\item \(r\ge6\): Lemma~\ref{t3:generic}.
\end{itemize}

\emph{Minima.} Let \(r\ge3\), \(r\ne5\), so \(t_r=\lceil c_r/r\rceil\). By
Corollary~\ref{capall:partial}, every cover with kernel order \(p^{t_r}\)
killing \(\Lambda^3V\) is a minimum with central elementary Frattini kernel,
and the fixed-base classes are the \(t_r\)-dimensional
\(S\le\beta V\oplus\Lambda^2V\) with \(\Lambda^3V\le\im\mu_S\). Let \(X\) be
the projection of \(S\) to \(\beta V\cong V\), of dimension \(x\), and
\(W=S\cap\Lambda^2V\), of dimension \(t_r-x\). An element of \(V\otimes S\)
has zero quadratic component exactly when its part in
\(V\otimes S'\cong V\otimes X\), for a complement \(S'\) of \(W\), lies in the
kernel of multiplication \(V\otimes X\to\Sym^2V\), of dimension
\(\binom x2\). So the cubic elements of \(\im\mu_S\) form a space of
dimension at most \(r(t_r-x)+\binom x2\), which is at most \(r(t_r-1)<c_r\)
if \(x\ge1\), since \(\binom x2\le r(x-1)\) for \(1\le x\le r\). Hence
\(x=0\), \(S\le\Lambda^2V\), and \(\Dk(E)=\im\mu_S=V\wedge S=\Lambda^3V\).
\end{proof}

\begin{remark}
\label{t3:remarks}
(1) At \(r=3\) every nonzero two-form works, giving \(p^2+p+1\) fixed-base
minima; at \(r=4\) the minima are the \(p^2(p^3-1)\) lines of nondegenerate
forms, the exceptional case of Theorem~\ref{symrig:minimum-and-rigidity}.

(2) At \(r=5\), \(\dim\Lambda^3V=10=r(t_5-1)\), so
Theorem~\ref{capall:full-row-gap} leaves room for kernels of order \(p^3\)
that are not central elementary (Question~(2) of
Section~\ref{further:section}). Every minimum is Frattini by
Lemma~\ref{simstr:minimum-frattini}. Among the central
elementary minima the row space lies in \(\Lambda^2V\): in the count above,
\(x\ge2\) leaves cubic elements of dimension at most six, while \(x=1\)
leaves \(V\wedge W\) with \(\dim W=2\), excluded by Lemma~\ref{t3:five}.

(3) A single class \(u\wedge v\wedge w\ne0\) costs \(p\): it is nonzero, so
by Theorem~\ref{dpc:p-group-capacity} every killing kernel has order
divisible by \(p\), and a Heisenberg extension in the coordinates \(v,w\)
kills it. Compare the last example of \cite[\S3.2]{KapustinThorngren}, in which the
anomaly \(-\frac1nA_1\cup A_2\cup A_3\) of a \(\Z_n^3\) symmetry arises from
the extension \(\Z_n^2\to H_n\times\Z_n^2\to\Z_n^3\), with \(H_n\) the
discrete Heisenberg group; for \(n=p\) the class vanishes on this extension
by Lemma~\ref{singleea:row-completion}, and the kernel has order \(p^2\). The simultaneous cost \(p^{\lceil(r-1)(r-2)/6\rceil}\) of
\(\Lambda^3V\) for \(r\ne5\) compares with \(p^{\lceil(r^2+5)/6\rceil}\) for
all of \(H^3(C_p^r,\T)\): the quadratic summand adds about \((r+1)/2\) rows.
Since the rows of a whole-target minimum would have to satisfy
\(V\wedge(S\cap\Lambda^2V)=\Lambda^3V\) if \(S\) contained \(\beta V\), and
\(r+t_r>m_r\) for \(r\ge3\), the row space of a whole-target minimum never
contains \(\beta V\) when \(r\ge3\).
\end{remark}
\section{Partial targets}
\label{symrig:section}

Let \(p\) be odd. For a subgroup \(U\le H^3(G,\T)\) the \emph{restriction
index} is
\[
 \crk(G,U)=\min\{[G:H]:H\le G,\ \res_HU=0\}.
\]
For a single class it is a lower bound for the cost \cite{SingleClassCost}. For a
subgroup it is not; and although all minima of the whole target are
central, a partial target can have a noncentral minimum. This section gives
an example of each. The alternating factor-cup description used for
exterior targets is classical \cite[Lemma~9.3]{PeyreHomogeneous}; the
capacity bound and the full-row loss allow the comparison with arbitrary
finite covers.

\subsection{Symplectic targets}

Let \(V=R\oplus\bigoplus_{i=1}^mV_i\) with \(\dim R=h\ge0\),
\(\dim V_i=2d_i\ge4\) and \(m\ge1\), let \(x_{ia},y_{ia}\)
(\(1\le a\le d_i\)) be a basis of \(V_i\), and put
\begin{equation}
 A_i=\sum_{a=1}^{d_i}x_{ia}\wedge y_{ia},\qquad
 F=\langle A_1,\ldots,A_m\rangle,\qquad U=V\wedge F\le\Lambda^3V .
 \label{symrig:target-data}
\end{equation}

\begin{lemma}[Exterior saturation]
\label{symrig:exterior-saturation}
The map \(V\otimes F\to\Lambda^3V\), \(u\otimes A\mapsto u\wedge A\), is
injective, so \(\dim U=rm\), where \(r=\dim V=h+2\sum_id_i\). Except when \(m=1\), \(h=0\), \(d_1=2\),
\begin{equation}
 \{B\in\Lambda^2V:V\wedge B\subseteq U\}=F;
 \label{symrig:saturation}
\end{equation}
in the exceptional case \(U=\Lambda^3V\).
\end{lemma}

\begin{proof}
In a relation \(\sum_iu_i\wedge A_i=0\), write \(u_i=u_i^R+\sum_ju_i^j\). For
\(j\ne i\) the multidegree \((2_i,1_j)\) component is \(A_i\wedge u_i^j\), and
the \((2_i,1_R)\) component is \(A_i\wedge u_i^R\); these vanish separately,
and since \(A_i\ne0\) and \(\Lambda^2V_i\otimes V_j\to\Lambda^3V\) is injective,
\(u_i^j=0\) for \(j\ne i\) and \(u_i^R=0\). The remaining components give
\(u_i^i\wedge A_i=0\) in each block. If \(u_i^i\ne0\), this puts \(A_i\) in
\(u_i^i\wedge V_i\), whose elements have rank at most two, contrary to
\(\rank A_i\ge4\).

Let \(V\wedge B\subseteq U\). For a cross-block part of \(B\) in
\(V_i\wedge V_j\), written \(\sum_sa_s\wedge b_s\) with a basis \(b_s\) of
\(V_j\), testing with \(x\in V_i\) and projecting to multidegree
\((2_i,1_j)\) gives \(x\wedge a_s\in kA_i\); a decomposable form is not a
nonzero multiple of \(A_i\), so \(a_s=0\). The same test removes the
block--\(R\) parts, and testing with \(0\ne x\in V_1\) in multidegree
\((1_1,2_R)\) removes the \(\Lambda^2R\) part. If \(m\ge2\) or \(h>0\), testing
the internal part \(B_i\in\Lambda^2V_i\) with a one-form outside \(V_i\) gives
\(B_i\in kA_i\). It remains to treat \(m=1\), \(h=0\), \(d=d_1\ge3\). Wedging
with \(A=A_1\) is injective on \(\Lambda^2V\): a coefficient of a two-form
involving two different symplectic pairs is isolated after wedging with a
third pair, and \(\sum_ab_ax_a\wedge y_a\) has product with \(A\) with
coefficients \(b_a+b_b\) (\(a\ne b\)), which vanish for three indices only if
all \(b_a=0\), as \(p\) is odd. Define \(\Theta:V\to V\) by
\(x\wedge B=\Theta(x)\wedge A\), using the injectivity of \(x\mapsto x\wedge A\).
Wedging with \(x\) gives \(x\wedge\Theta(x)\wedge A=0\), so
\(x\wedge\Theta(x)=0\) and \(\Theta=\lambda\,\mathrm{id}\); then \(x\wedge(B-\lambda A)=0\) for all \(x\), and
\(B=\lambda A\). In the exceptional case \(x\mapsto x\wedge A\) is an
injection between four-dimensional spaces.
\end{proof}

\begin{theorem}[Symplectic targets]
\label{symrig:minimum-and-rigidity}
For the target \eqref{symrig:target-data},
\begin{equation}
 \begin{gathered}
 \efin(G,U)=\eab(G,U)=\ecent(G,U)=\eea(G,U)=p^m,\\
 \crk(G,U)=p^{d_1+\dots+d_m}.
 \end{gathered}
 \label{symrig:exact-costs}
\end{equation}
Every minimum has central elementary Frattini kernel \(C_p^m\), and its full
inflation kernel is exactly \(U\). Unless \(m=1\), \(h=0\), \(d_1=2\), there is
a unique minimum up to isomorphism over the identity of \(G\); its total
group is
\begin{equation}
 C_p^h\times\prod_{i=1}^mX_i,\qquad |X_i|=p^{1+2d_i},\quad
 Z(X_i)=[X_i,X_i]=\Phi(X_i)\cong C_p,
 \label{symrig:actual-product}
\end{equation}
with each \(X_i\) of exponent \(p\). In the exceptional case the fixed-base
minima are parametrized by the lines of nondegenerate forms in
\(\Lambda^2V\).
\end{theorem}

\begin{proof}
The bilinear factors \(f_i(g,g')=\sum_ax_{ia}(g)y_{ia}(g')\) define
\(E_f=k^m\times G\) with \((a,g)(b,g')=(a+b+f(g,g'),g+g')\). Their alternating
commutators are independent nondegenerate block forms, so \(E_f\) is the
product \eqref{symrig:actual-product}; the \(p\)-th power of \((a,g)\) has
fibre coordinate \(pa+\binom p2f(g,g)=0\), so \(E_f\) has exponent \(p\) and
kernel \([E_f,E_f]=\Phi(E_f)=k^m\). By Lemma~\ref{singleea:row-completion},
\(E_f\) kills the classes \(\sum_iu_i\wedge A_i\), which exhaust \(U\), with a
primitive for every representative. As \(\dim U=rm\),
Corollary~\ref{dpc:whole-elementary-lower-bound} gives the lower bound
\(p^m\), and by Corollary~\ref{capall:partial} the minima are central
elementary Frattini and correspond to the \(m\)-dimensional row spaces \(S\)
with \(U\le\im\mu_S\). Since \(\dim(V\otimes S)=rm\), \(\Dk(E)=\im\mu_S=U\).
The quadratic images of a row \(\beta v+B\) are \(uv\), \(u\in V\), and \(U\)
is exterior, so \(v=0\); thus \(S\le\Lambda^2V\), \(V\wedge S\subseteq U\),
and \(S=F\) by \eqref{symrig:saturation} outside the exceptional case. In
the exceptional case \(S=kB\), and \(V\wedge B=\Lambda^3V\) exactly when
\(B\) has rank four.

For the restriction index, let \(H\le G\) kill \(U\), and let \(H_i\) be its
projection to \(V_i^\vee\). The classes of \(V_i\wedge A_i\) restricted to \(H\)
are pulled back from \(H_i\), and \(\Lambda^3H_i^\vee\to\Lambda^3H^\vee\) is
injective because \(H\to H_i\) is onto; so restricting \(V_i\wedge A_i\) gives
\(\ell\wedge(A_i|_{H_i})=0\) for every \(\ell\in H_i^\vee\); if
\(\dim H_i\ge3\) this forces \(A_i|_{H_i}=0\), so \(\dim H_i\le d_i\) by
nondegeneracy, and if \(\dim H_i\le2\) the same holds as \(d_i\ge2\). So
\(\dim H\le h+\sum_id_i\). Conversely \(R^\vee\) plus a Lagrangian in each
block attains this and annihilates every \(A_i\).
\end{proof}

\begin{corollary}[An unbounded restriction overestimate]
\label{symrig:unbounded-common-restriction-gap}
For a single symplectic block of dimension \(2d\ge6\) and \(R=0\), one has
\(\efin(G,U)=p\) and \(\crk(G,U)=p^d\), while
\(\efin(G,\omega)=\crk(G,\omega)=p\) for every \(0\ne\omega\in U\). So the
common restriction index can exceed the simultaneous cost by the factor
\(p^{d-1}\), even when the minimum is unique.
\end{corollary}

\begin{proof}
Every nonzero \(\omega\in U\) is \(u\wedge A\), \(u\ne0\), and vanishes on
\(\ker u\); a nonzero class needs a kernel of order divisible by \(p\)
(Theorem~\ref{dpc:p-group-capacity}), and \(\efin(G,\omega)\le\efin(G,U)=p\).
\end{proof}

\begin{remark}[Three classes determine the minimum]
\label{sparse:three-classes}
Let \(\rank A=2d\ge6\), \(W\le V\) and \(U=W\wedge A\), and put
\(\mathcal I_B=V\wedge B\) for \(0\ne B\in\Lambda^2V\). If \(\dim W\ge3\), the
central extension \(E_A\) defined by the ordered bilinear representative of
\(A\) is the only fixed-base minimum killing \(U\); its kernel has order
\(p\), its full inflation kernel is \(\mathcal I_A\), and its total group is
\(C_p^{r-2d}\times X\) with \(|X|=p^{1+2d}\), \(X\) of exponent \(p\) and
\(Z(X)=[X,X]=\Phi(X)\cong C_p\). If \(W=\langle u_1,u_2\rangle\), then
\(B=A+u_1\wedge u_2\) gives a second minimum.

Indeed, wedging with \(A\) is injective on \(V\), since \(u\wedge A=0\) would
put \(A\) in \(u\wedge V\); so \(\dim U=\dim W\le r\), and
Corollary~\ref{capall:partial} applies with \(n=1\). The minima are the
central covers with one row \(\beta v+B\) and
\(U\le\{(uv,u\wedge B):u\in V\}\); as \(U\) is exterior and multiplication
by \(v\ne0\) is injective on \(V\), \(v=0\), and the minima correspond to the
lines \(kB\) with \(U\le\mathcal I_B\). Let \(B\notin kA\) and
\(u\wedge A=v\wedge B\ne0\). Then \(u\wedge v\wedge A=0\), and if \(u,v\)
were independent this would put \(A\) in \(\langle u,v\rangle\wedge V\), of
rank at most four; so \(v=\lambda u\), and \(A-\lambda B\) is a nonzero form
of rank two, \(a\wedge b\). The scalar \(\lambda\) does not depend on \(u\),
since two values would write \(A\) as a combination of two forms of rank two;
hence \(\mathcal I_A\cap\mathcal I_B=\langle a,b\rangle\wedge A\) has
dimension at most two, and \(\dim W\ge3\) forces \(kB=kA\). A symplectic
basis of the support of \(A\), extended to a basis of \(V\), splits \(E_A\) as
stated, as in the proof of Theorem~\ref{symrig:minimum-and-rigidity}. For
\(W=\langle u_1,u_2\rangle\), wedging with \(u_1\) or \(u_2\) kills
\(u_1\wedge u_2\), so \(W\wedge B=W\wedge A\), and \(B\notin kA\) because
\(\rank A\ge6\). The two minima can have nonisomorphic total groups: for
\(r=6\), \(A=x_1\wedge y_1+x_2\wedge y_2+x_3\wedge y_3\),
\(B=A-x_1\wedge y_1\) and \(W=\langle x_1,y_1\rangle\), their centres have
orders \(p\) and \(p^3\). The rank assumption cannot be lowered to four: on a
four-dimensional base every nondegenerate form \(A\) has
\(V\wedge A=\Lambda^3V\), so distinct lines of nondegenerate forms give different
fixed-base minima even for \(W=V\).
\end{remark}

\subsection{A noncentral minimum}
\label{r3boundary:section}

Let \(G=k^3\) with \(V=\langle v,y,w\rangle\), and put
\(\epsilon_p=1\) for \(p=3\), \(\epsilon_p=0\) for \(p\ge5\),
\(q_p=v^2+\epsilon_pvy\in\Sym^2V\) and \(\vartheta=v\wedge y\wedge w\).

\begin{theorem}
\label{r3boundary:noncentral-minimum}
For \(U_p=\langle q_p,\vartheta\rangle\), \(\efin(G,U_p)=\eab(G,U_p)=\ecent(G,U_p)=\eea(G,U_p)=p^2\). There is a
minimum \(E_p\to G\) whose elementary kernel \(K=\Phi(E_p)\cong C_p^2\) is not
central, with \(\Dk(E_p)=U_p\) exactly; there is also a central elementary
minimum, whose inflation kernel has dimension four.
\end{theorem}

\begin{proof}
For standard representatives let
\(c_p(i,i')=\lfloor(\tilde i+\tilde i')/p\rfloor\), so that
\(c_p(v(g),v(g'))\) is the carry \(c_v(g,g')\) of
Section~\ref{basis:section}, and
\(B_2(i)=i(i-1)/2\in k\). On \(k^2\times G\), with fibre coordinates
\((a,b)\) and \(g=(i,s,e)\) the coordinates of \(v,y,w\), define
\[
 (a,b;g)(a',b';g')=\bigl(a+a'+is',\ b+b'+ia'+B_2(i)s'+c_p(i,i');\ g+g'\bigr).
\]
This is the law \eqref{capall:d2-cocycle} with \(\rho_g(a,b)=(a,b+ia)\) and
\(f(g,g')=(is',B_2(i)s'+c_p(i,i'))\); the action is a homomorphism, and
\(B_2(i+i')=B_2(i)+B_2(i')+ii'\) together with the carry identity gives the
twisted cocycle identity. So \(E_p\) is a group of order \(p^5\) with kernel
\(K=k^2\). With \(z=(1,0;0)\), \(c=(0,1;0)\) and lifts \(x,Y,W\) of the
coordinate elements, conjugation by \(x\) sends \(z\) to \(zc\) and fixes
\(c\), \(Y\) and \(W\) centralize \(K\), the commutators of \(x\) with \(Y\) and
with \(z\) are \(z\) and \(c\), and \(x^p=c\). Hence
\([E_p,E_p]=K=\Phi(E_p)\not\le Z(E_p)\); the group has class three and
exponent \(p^2\).

Let \(\lambda(a,b)=j(a)\) and \(\chi(a,b)=j(b)\) in \(K^*\), so that
\(g\lambda=\lambda\) and \(g\chi=\chi-v(g)\lambda\). For
\(g=(i,s,e)\), \(g'=(i',s',e')\), \(g''=(i'',s'',e'')\) put
\[
 \begin{aligned}
 C_v((a,b;g),(a',b';g'))&=j\Bigl(v(g)b'+\tfrac12v(g)^2a'\Bigr),\\
  L_v(g,g',g'')&=j\Bigl(i\{B_2(i')s''+c_p(i',i'')\}+\tfrac12i^2i's''\Bigr).
 \end{aligned}
\]
Expanding the four faces gives \(DC_v=\pi^*L_v\). The cocycle \(L_v\)
depends only on the coordinates of \(v\) and \(y\), so
\([L_v]\in\Sym^2\langle v,y\rangle\); on the cycles of
Lemma~\ref{simact:elementary-ordinary-basis} it pairs to \(1/p\) with
\(z_v\), to \(0\) with \(z_y\), and to \(j(\frac12\sum_{n\in k}n^2)\) with
\(z_{vy}\), the only contributions being \([ne_v\mid e_v\mid e_y]\) with
numerator \(n^2/2\). The half-sum is \(1\) at \(p=3\) and \(0\) for \(p\ge5\),
so \([L_v]=q_p\). The cochain \(C_\vartheta((a,b;g),(a',b';g'))=j(w(g)a')\) has
\(DC_\vartheta=\pi^*L_\vartheta\) with \(L_\vartheta(g,g',g'')=j(w(g)v(g')y(g''))\), of class \(\vartheta\).
So \(U_p\le\Dk(E_p)\).

Conversely, take \(R=kc\) and \(A=K/R=kz\). Then \(R\le K\cap Z(E_p)\), \(A\)
is central in \(E_p/R\), and we are in the setting of
Section~\ref{cap2:section} with \(a=1\). The quotient \(E_p/R\) is central
elementary Frattini with the single row \(v\wedge y\), the action tensor is
\(v\otimes\bar\lambda\), where \(\bar\lambda\in A^\vee\) is the coordinate of
\(z\), of rank one, and \(\tau=0\) because \(K\) is elementary; so
\eqref{capall:rank-one-loss} gives \(\dim\Dk(E_p)\le3\cdot1-1=2\), and
\(\Dk(E_p)=U_p\).

A competitor whose kernel has \(p\)-valuation at most one has, by the
reduction in the proof of Theorem~\ref{dpc:p-group-capacity}, a subcover
\(H\to G\) that kills \(U_p\) and whose kernel \(J\le\Phi(H)\) has order at
most \(p\). As \(U_p\ne0\), \(|J|=p\); a normal subgroup of order \(p\) of a
\(p\)-group is central, so the inflation kernel of \(H\) is
\(\{(u\ell,u\wedge B):u\in V\}\) for one row \(\beta\ell+B\)
(Lemma~\ref{simstr:central-elementary-full-kernel}). If
\(\ell=0\) it misses \(q_p\); if \(\ell\ne0\), multiplication by \(\ell\) is
injective on \(V\) and it misses the pure cubic \(\vartheta\). So every killing
kernel order is divisible by \(p^2\). Finally the rows
\(\beta(v+\epsilon_py)\) and \(v\wedge y\) define a central elementary
Frattini cover with \(\Dk=(v+\epsilon_py)V\oplus\langle\vartheta\rangle\supseteq U_p\),
of dimension four.
\end{proof}

Here \(\lceil\dim U_p/3\rceil=1<2\), so the example lies outside the
dimension-sharp range of Corollary~\ref{capall:partial}.
\section{Further questions}
\label{further:section}

(1) \emph{Abelian \(p\)-groups.} For a finite abelian \(p\)-group \(G\) of
rank \(r\), Theorem~\ref{dpc:p-group-capacity} shows that the \(p\)-part
\(p^n\) of the kernel order of every cover killing \(H^3(G,\T)\) satisfies
\(n\ge\log_p|H^3(G,\T)|/r\) and \(p^nH^3(G,\T)=0\). Is the whole-target cost
the least \(p^n\) satisfying these two conditions, as it is for \(C_p^r\) and
for cyclic groups? The homocyclic groups \((\Z/p^e)^r\) with \(e,r\ge2\) and
the group \(\Z/p^2\times\Z/p\) are the first cases. One approach would
combine a count as in Section~\ref{simall:section}, with rows in
\(H^2(G,\Z/p^e)\), with a full-row loss for kernels of higher exponent.

(2) \emph{The cubic summand in rank five.} At \(r=5\) the cubic summand costs
\(p^3\), one more than its capacity order (Theorem~\ref{t3:cost}). Are all of
its minima central (Remark~\ref{t3:remarks})?

(3) \emph{Degree four.} What is \(\efin(C_p^r,H^4(C_p^r,\T))\)? Here a
central cyclic fibre contributes through \(d_2^{2,1}\), whose source
\(H^2(Q,\F_p)\) depends on the intermediate cover \(Q\), and through
\(d_4^{0,3}\), since \(H^3(C_p,\T)\cong\F_p\) is nonzero; a capacity bound in
degree four has to account for both.

(4) \emph{Partial targets.} Which subgroups \(U\le H^3(C_p^r,\T)\) outside
the dimension-sharp range of Corollary~\ref{capall:partial} have only
central minima (compare Theorem~\ref{r3boundary:noncentral-minimum}), and
can \(\ecent(G,U)\) exceed \(\efin(G,U)\)?

(5) \emph{Maximal rank for \(3\mid r\).} Let \(3\mid r\), \(r\ge6\), and
\(t=\lfloor(r-1)(r-2)/6\rfloor\). Is the multiplication map
\(V\otimes\langle A_1,\ldots,A_t\rangle\to\Lambda^3V\) injective for generic
two-forms \(A_i\) over fields of characteristic different from two? For
\(r=6\) and \(r=9\) this is part of the computer verification of
\cite[Theorem~10.5 and \S11]{FrobergLofwalGeneric}, and one tuple with an
injective map over a prime field settles a given rank in that characteristic
and in characteristic zero, as in the proof of
Corollary~\ref{t3:maximal-rank}. With that corollary, an affirmative answer
gives maximal rank in degree three for two-forms in every rank \(r\ge6\). A
count like the one for event~(A) in the proof of Lemma~\ref{two:rows} may
apply.
\appendix
\section{The differential \texorpdfstring{\(d_2^{0,2}\)}{d2} for an abelian kernel}
\label{capall:d2-subsection}

We compute \(d_2^{0,2}\) on an invariant multiplier of an abelian normal
subgroup by an explicit cochain. Let \(E\) be a group, \(K\trianglelefteq E\)
abelian and \(G=E/K\), written additively; commutativity of \(G\) is not
used. Choose a section \(g\mapsto s_g\) with \(s_0=1\), and put
\(\rho_g(x)=s_gxs_g^{-1}\) and \(s_gs_h=f(g,h)s_{g+h}\). Every element of \(E\)
is uniquely \(as_g\) with \(a\in K\), \(\rho:G\to\Aut K\) is a homomorphism,
and
\begin{equation}
 \begin{gathered}
 (as_g)(bs_h)=\bigl(a+\rho_gb+f(g,h)\bigr)s_{g+h},\\
 \rho_gf(h,l)-f(g+h,l)+f(g,h+l)-f(g,h)=0 .
 \end{gathered}
 \label{capall:d2-cocycle}
\end{equation}
The dual \(K^*=\Hom(K,\T)\) carries the action
\((g\phi)(x)=\phi(\rho_{-g}x)\), and \(D_G\) denotes the normalized
inhomogeneous differential of \(G\) with coefficients in \(K^*\).

\emph{The spectral sequence.} Let \(\mathcal A^n\) be the normalized
cochains \(E^n\to\T\) with the trivial-coefficient differential \(D\), and
\(\mathcal A=\bigoplus_n\mathcal A^n\). Following
\cite[Chapter~II, \S1, p.~118]{HochschildSerreOriginal}, let
\(\mathcal A_m\cap\mathcal A^n\) (\(0\le m\le n\)) consist of the cochains
vanishing whenever \(n-m+1\) of their arguments lie in \(K\), and
\(\mathcal A_m^*\cap\mathcal A^n\) of those depending only on the first
\(n-m\) arguments and on the cosets modulo \(K\) of the last \(m\). For
\(m=0\) both conditions are empty, so
\(\mathcal A_0=\mathcal A_0^*=\mathcal A\), and normalization gives
\(\mathcal A_m^*\subseteq\mathcal A_m\). These filtrations define the
Lyndon--Hochschild--Serre spectral sequence
\cite[Chapter~III, \S1, p.~126]{HochschildSerreOriginal}, and the inclusion
of the filtration \((\mathcal A_m^*)\) in \((\mathcal A_m)\) induces
isomorphisms of the terms \(E_r\), \(r\ge1\). By
\cite[Chapter~II, \S2, Theorem~1, p.~121; \S4, Theorem~2, p.~125; \S1,
Proposition~1, p.~119]{HochschildSerreOriginal}, the maps
\(r_m(c)(g_1,\ldots,g_m)(x_1,\ldots,x_q)=c(x_1,\ldots,x_q,s_{g_1},\ldots,s_{g_m})\)
(\(x_t\in K\)) induce \(E_2^{m,q}\cong H^m(G,H^q(K,\T))\), where \(G\) acts on
\(H^q(K,\T)\) through \(x\mapsto\rho_{-g}x\) on the arguments
\cite[Chapter~I, \S7]{HochschildSerreOriginal}. Thus \(H^1(K,\T)=K^*\) with
the action above, \(E_1^{0,q}=H^q(K,\T)\) by restriction to \(K^q\), and,
since no differential enters the column \(m=0\),
\(E_3^{0,2}=\ker d_2^{0,2}\). We identify \(H^2(K,\T)\) with
\(\Hom(\Lambda^2K,\T)\) by \([c]\mapsto c(x,y)-c(y,x)\).

\emph{Data.} Let \(B\) be a \(G\)-invariant alternating bicharacter on \(K\),
and \(\gamma\) a \(G\)-invariant bicharacter with
\(\gamma(x,y)-\gamma(y,x)=B(x,y)\). Such \(\gamma\) exists if \(|K|\) is odd,
namely \(\gamma=\tfrac{e+1}2B\) with \(e=\exp K\), and if \(G\) acts
trivially, by the triangular choice in the proof of
Lemma~\ref{simstr:central-capacity-loss}. Being bilinear, \(\gamma\) is a
normalized two-cocycle of \(K\) with class \(B\). Put
\(B^\sharp(x)=B(x,\cdot\,)\). Invariance makes \(B^\sharp:K\to K^*\)
equivariant, so \(B^\sharp f\) is a normalized twisted two-cocycle of \(G\);
changing the section changes \(f\) by \(D_Gc\) and \(B^\sharp f\) by
\(D_G(B^\sharp c)\).

\begin{lemma}
\label{capall:d2-cochains}
The cochain
\(\sigma^*(as_g,bs_h)=\gamma(a,\rho_gb)+\gamma\bigl(f(g,h),a+\rho_gb\bigr)\)
is normalized and restricts to \(\gamma\) on \(K\times K\). For
\(x=as_g\), \(y=bs_h\), \(z=cs_l\),
\begin{equation}
 D\sigma^*(x,y,z)=B\bigl(a,\rho_gf(h,l)\bigr)+\Omega(g,h,l),
 \label{capall:d2-star}
\end{equation}
where \(\Omega\) is a normalized function of \((g,h,l)\) alone. In particular
\(D\sigma^*\in\mathcal A_2^*\).
\end{lemma}

\begin{proof}
Normalization follows from \(f(0,h)=f(g,0)=0\), and on \(K\times K\) only
\(\gamma(a,b)\) survives. Write \(f_1=f(g,h)\), \(f_2=f(h,l)\),
\(f_3=f(g+h,l)\), \(f_4=f(g,h+l)\), so that \(f_4-f_3=f_1-\rho_gf_2\) by
\eqref{capall:d2-cocycle}, and let \(n_{xy}=a+\rho_gb+f_1\),
\(n_{yz}=b+\rho_hc+f_2\) and
\(n_{xyz}=n_{xy}+\rho_{g+h}c+f_3=a+\rho_gn_{yz}+f_4\) be the fibre
coordinates of \(xy\), \(yz\), \(xyz\). We use bilinearity and
\(\gamma(\rho_gu,\rho_gv)=\gamma(u,v)\). For
\(\sigma_0(as_g,bs_h)=\gamma(a,\rho_gb)\), expanding
\(\gamma(n_{xy},\rho_{g+h}c)\) and \(\gamma(a,\rho_gn_{yz})\) gives
\(D\sigma_0(x,y,z)=\gamma(a,\rho_gf_2)-\gamma(f_1,\rho_{g+h}c)\). For
\(\sigma_1(x,y)=\gamma(f_1,a+\rho_gb)\),
\[
 D\sigma_1(x,y,z)=\gamma(f_2,b+\rho_hc)-\gamma(f_3,n_{xyz}-f_3)
 +\gamma(f_4,n_{xyz}-f_4)-\gamma(f_1,a+\rho_gb).
\]
Write \(\gamma(f_4-f_3,n_{xyz})=\gamma(f_1,n_{xyz})-\gamma(\rho_gf_2,n_{xyz})\)
and expand \(n_{xyz}\) in its first form in the first term and in its second
form in the second. This gives
\(D\sigma_1(x,y,z)=\gamma(f_1,\rho_{g+h}c)-\gamma(\rho_gf_2,a)+\Omega(g,h,l)\)
with
\[
 \Omega=\gamma(f_1,f_1+f_3)-\gamma(\rho_gf_2,f_4)
 +\gamma(f_3,f_3)-\gamma(f_2,f_2)-\gamma(f_4,f_4).
\]
Adding, \(D\sigma^*=\gamma(a,\rho_gf_2)-\gamma(\rho_gf_2,a)+\Omega\), which
is \eqref{capall:d2-star}. Since \(D\sigma^*\) is normalized and the first
term of \eqref{capall:d2-star} vanishes at \((1,s_h,s_l)\), \((s_g,1,s_l)\)
and \((s_g,s_h,1)\), \(\Omega\) is normalized. The right side of
\eqref{capall:d2-star} depends only on \(x\) and the cosets of \(y,z\).
\end{proof}

\begin{proposition}
\label{capall:d2-abelian}
Let \(B\) be a \(G\)-invariant alternating bicharacter on \(K\) that admits a
\(G\)-invariant bicharacter \(\gamma\) with \(\gamma(x,y)-\gamma(y,x)=B(x,y)\)
(for instance \(|K|\) odd, or \(G\) acting trivially on \(K\)). Then, under
the identification
\(E_2^{2,1}=H^2(G,K^*)\),
\begin{equation}
 d_2^{0,2}(B)=-[B^\sharp f].
 \label{capall:d2-formula}
\end{equation}
In particular \(B\in E_3^{0,2}\) if and only if \([B^\sharp f]=0\), and
\(B\mapsto[B^\sharp f]\) is a homomorphism.
\end{proposition}

\begin{proof}
By Lemma~\ref{capall:d2-cochains}, \(\sigma^*\in\mathcal A_0^*\) has
\(D\sigma^*\in\mathcal A_2^*\) and restriction class \(B\), so it represents
\(B\) in
\(E_2^{*0,2}\cong E_2^{0,2}\), and \(d_2(B)\) is represented by
\(D\sigma^*\). Since \(\Omega\) is normalized,
\[
 r_2(D\sigma^*)(g,h)(a)=D\sigma^*(a,s_g,s_h)=B\bigl(a,f(g,h)\bigr)
 =-(B^\sharp f)(g,h)(a).
\]
The last assertions follow from \(E_3^{0,2}=\ker d_2^{0,2}\) and
additivity.
\end{proof}

This is the familiar description of \(d_2^{0,2}\) as contraction with the
extension class. For an abelian kernel of exponent dividing \(n\) and
coefficients \(\Z/n\), Sawin and Wood
\cite[\S6.3, Lemma~6.4 and Remark~6.5]{SawinWoodUnramified} deduce from
Huebschmann's description of the differentials
\cite{HuebschmannAutomorphisms} that
\(d_2^{0,2}=d_{2,1}^{0,2}+d_{2,2}^{0,2}\), where \(d_{2,1}^{0,2}\) is this
contraction and \(d_{2,2}^{0,2}\) vanishes on classes represented by
invariant cocycles; Proposition~\ref{capall:d2-abelian} is the case
\(d_{2,2}^{0,2}=0\). We include the cochain computation because we need
circle coefficients, noncentral kernels and a definite sign.
In the central case it gives \eqref{simstr:low-column}. If \(R\le K\) is
central in \(E\) with \(G\) acting trivially on \(A=K/R\), and \(B\) is
inflated from an alternating form \(\bar B\) on \(A\) with values in \(\T\),
then the inflation of the triangular lift of \(\bar B\) is a
\(G\)-invariant lift of \(B\), so
Proposition~\ref{capall:d2-abelian} applies to \(E\) and to \(E/R\).
Moreover \(B(f(g,h),x)=\bar B(\bar f(g,h),\bar x)\) for the factor
\(\bar f=f\bmod R\) of \(E/R\), so \eqref{capall:d2-formula} for \(E\) is the
image of \eqref{capall:d2-formula} for \(E/R\) under \(\Hom(A,\T)\to K^*\).
\section{Explicit rows at small ranks in characteristic two}
\label{two:small-rank-appendix}

We prove the spanning assertion for the rows of Table~\ref{two:table}.
The rows were found by a computer search; the proof below does not use a
computer.
Let \(\varphi\in Q_r^*\) annihilate every \([x_i s_j]\), and write
\[
 \begin{aligned}
 a_i&=\varphi[x_i^3],\\
 b_{ij}&=\varphi[x_i^2x_j]=\varphi[x_ix_j^2]\quad(i<j),\\
 c_{ijk}&=\varphi[x_ix_jx_k]\quad(i<j<k).
 \end{aligned}
\]
These are all the coordinates of \(\varphi\), by Lemma~\ref{two:target}.
Denote the equation \(\varphi[x_i s_j]=0\) by \(E(j,i)\); so \(j\) is the
index of the row \(s_j\) of Table~\ref{two:table} and \(i\) that of the
variable.
All substitutions below take place in \(\F_2\). We show that every
coordinate vanishes. Thus no nonzero linear form on \(Q_r\) vanishes on the
image of \(\mu_S\), so \(\mu_S\) is onto. The rows are
then independent, since \(b_r>r(m_r-1)\).

\subsection*{Ranks one to four}

For \(r=1,2\), the square rows give every basis class of \(Q_r\).
For \(r=3\), the rows \(s_2=x_2^2\) and \(s_3=x_3^2\) give
\(a_2=a_3=b_{12}=b_{13}=b_{23}=0\). The equations \(E(1,1)\) and
\(E(1,3)\) then give \(a_1=c_{123}=0\).

For \(r=4\), the square row \(s_2\) first gives
\(a_2=b_{12}=b_{23}=b_{24}=0\). The equations from \(s_3,s_4\) give
\[
 \begin{gathered}
 E(3,2):\ c_{123}=0,\qquad
 E(3,3):\ a_3=b_{13},\qquad
 E(3,4):\ c_{134}=b_{34},\\
 E(4,1):\ c_{124}=b_{14},\qquad
 E(4,3):\ c_{234}=b_{34},\qquad
 E(4,4):\ a_4=0.
 \end{gathered}
\]
Now \(E(1,1)\) gives \(a_1=c_{134}\), and \(E(1,2)\) gives
\(c_{234}=0\). Hence \(b_{34}=c_{134}=a_1=0\). Finally \(E(1,3)\)
and \(E(1,4)\) give \(b_{13}=b_{14}=0\), so also \(a_3=c_{124}=0\).

\subsection*{Rank five}

The square row \(s_4\) gives \(a_4=b_{14}=b_{24}=b_{34}=b_{45}=0\).
The following equations, read in order, give the indicated zeroes;
each uses only the preceding substitutions:
\[
 \begin{array}{c|l}
 \text{equations}&\text{consequences}\\ \hline
 E(1,5)&b_{35}=0\\
 E(2,3),E(2,5)&b_{23}=b_{25}=0\\
 E(2,4),E(1,4)&c_{345}=c_{145}=0\\
 E(3,1),E(3,2),E(3,4)&c_{124}=c_{123}=c_{134}=0\\
 E(5,2),E(5,3),E(5,4),E(5,5)&c_{234}=c_{235}=c_{245}=a_5=0\\
 E(3,5),E(2,1),E(1,3)&c_{135}=b_{12}=b_{13}=0\\
 E(3,3),E(2,2),E(1,2)&a_3=a_2=c_{125}=0\\
 E(5,1),E(1,1)&b_{15}=a_1=0
 \end{array}
\]
For example, \(E(1,5)\) is \(b_{15}+b_{15}+b_{35}=0\).
All five \(a_i\), ten \(b_{ij}\), and ten \(c_{ijk}\) vanish.

\subsection*{Rank six}

Use the seven rows in Table~\ref{two:table}.
The substitutions on each line below are read from left to right.
\begin{enumerate}[label=\textup{(\arabic*)},leftmargin=*]
\item The equations \(E(1,1),\ldots,E(1,6)\) give
\[
 c_{136}=a_1,\quad c_{236}=b_{12},\quad b_{36}=b_{13},\quad
 c_{346}=b_{14},\quad c_{356}=b_{15},\quad b_{16}=b_{13}.
\]
\item The equations \(E(2,1),\ldots,E(2,6)\) give
\[
 b_{13}=b_{12},\quad c_{123}=a_2,\quad b_{23}=b_{12},\quad
 c_{134}=b_{24},\quad c_{135}=b_{25},\quad b_{26}=a_1.
\]
\item Equations \(E(3,1),E(3,6)\) give \(c_{145}=c_{456}=0\). Next, reading
the array row by row,
\[
 \begin{array}{c|c@{\qquad}c|c}
 E(5,1)&c_{124}=b_{15}&E(5,4)&b_{24}=0\\
 E(5,6)&c_{246}=b_{56}&E(6,1)&b_{15}=0\\
 E(6,2)&c_{126}=a_1&E(6,4)&c_{146}=b_{46}
 \end{array}
\]
For instance, \(E(5,4)\) is \(b_{45}+b_{45}+b_{24}=0\), and
\(E(6,1)\) is \(b_{16}+b_{16}+c_{124}=0\).
\item Equations \(E(7,1),\ldots,E(7,5)\) give
\[
 c_{125}=a_1,\quad b_{25}=a_1,\quad c_{235}=b_{12},\quad
 c_{245}=b_{56},\quad c_{256}=a_1.
\]
\item Equations \(E(4,2),E(4,4),E(4,5),E(4,6)\) give, respectively,
\[
 b_{12}=a_1,\qquad b_{56}=a_4,\qquad b_{45}=0,\qquad b_{46}=0.
\]
For the first, \(E(4,2)\) is \(b_{24}+b_{12}+b_{25}=0\).
For the last two the reduced equations are \(b_{45}+a_1+a_1=0\) and
\(b_{46}+a_1+a_1=0\).
\item Equations \(E(5,2),E(5,5),E(6,3),E(6,5),E(6,6)\) give
\[
 a_4=a_1,\qquad a_5=a_1,\qquad c_{234}=0,\qquad
 c_{156}=0,\qquad a_6=0.
\]
\item Equation \(E(3,2)\) is \(b_{23}+c_{126}+c_{245}=0\).
All three terms now equal \(a_1\), so \(a_1=0\). The preceding relations
kill every coordinate linked to \(a_1\). Finally
\[
 \begin{array}{c|cccccc}
 \text{equation}&E(3,3)&E(3,4)&E(3,5)&E(4,1)&E(4,3)&E(5,3)\\
 \text{consequence}&c_{345}=a_3&b_{34}=0&b_{35}=0&b_{14}=0&a_2=0&a_3=0
 \end{array}
\]
\end{enumerate}
These relations account for all \(6+15+20=41\) coordinates.

\subsection*{Rank seven}

Use the nine rows in Table~\ref{two:table}.
\begin{enumerate}[label=\textup{(\arabic*)},leftmargin=*]
\item Equations \(E(1,1),\ldots,E(1,7)\) give
\[
 \begin{gathered}
 c_{157}=a_1,\quad c_{257}=b_{12},\quad c_{357}=b_{13},\quad c_{457}=b_{14},\\
 b_{57}=b_{15},\quad c_{567}=b_{16},\quad b_{17}=b_{15}.
 \end{gathered}
\]
\item Equations \(E(2,1),\ldots,E(2,7)\) give
\[
 \begin{gathered}
 b_{12}=a_1,\quad a_2=a_1,\quad b_{23}=b_{13},\quad b_{24}=b_{14},\\
 b_{25}=b_{15},\quad b_{26}=b_{16},\quad b_{27}=b_{15}.
 \end{gathered}
\]
\item Equations \(E(3,1),\ldots,E(3,7)\) give
\[
 \begin{gathered}
 c_{126}=b_{13},\quad b_{16}=b_{13},\quad c_{236}=a_3,\quad c_{246}=b_{34},\\
 c_{256}=b_{35},\quad b_{36}=b_{13},\quad c_{267}=b_{37}.
 \end{gathered}
\]
\item Equation \(E(4,6)\) is \(b_{46}+b_{16}+b_{46}=0\), so
\(b_{13}=0\). The equations \(E(5,1),\ldots,E(5,7)\) then give
\[
 \begin{gathered}
 c_{123}=b_{15},\quad b_{15}=0,\quad b_{35}=0,\quad c_{234}=b_{45},\\
 c_{235}=a_5,\quad b_{56}=a_3,\quad c_{237}=0.
 \end{gathered}
\]
\item Equations \(E(6,1),E(6,2),E(6,3),E(6,5)\) give
\[
 c_{147}=0,\quad c_{247}=c_{125},\quad c_{347}=c_{135},\quad b_{14}=a_3.
\]
Then \(E(7,1),E(7,2),E(7,3),E(7,5),E(7,7)\) give
\[
 c_{146}=c_{127},\quad b_{34}=0,\quad c_{346}=b_{37},\quad
 c_{456}=a_1,\quad c_{467}=a_7.
\]
Here \(E(7,2)\) is \(b_{27}+c_{246}+b_{27}=0\), so
\(c_{246}=b_{34}=0\).
\item Equations \(E(8,1),\ldots,E(8,7)\) give
\[
 \begin{gathered}
 c_{135}=c_{124},\quad a_5=a_3,\quad b_{45}=0,\quad c_{345}=a_3,\\
 c_{245}=0,\quad c_{356}=0,\quad c_{125}=0.
 \end{gathered}
\]
Thus also \(c_{247}=c_{234}=0\).
\item Equations \(E(9,1),\ldots,E(9,7)\) give
\[
 \begin{gathered}
 c_{167}=0,\quad b_{37}=0,\quad c_{367}=0,\quad c_{134}=a_7,\\
 c_{124}=0,\quad c_{136}=b_{67},\quad c_{137}=b_{67}.
 \end{gathered}
\]
In particular \(c_{135}=c_{347}=c_{346}=c_{267}=0\).
\item Equations \(E(4,1),E(4,2),E(4,3),E(4,4),E(4,5),E(4,7)\) give
\[
 c_{127}=a_3,\quad a_3=0,\quad b_{67}=0,\quad b_{46}=a_4,\quad
 c_{156}=a_1,\quad b_{47}=a_7.
\]
The equation giving \(a_3=0\) is
\(E(4,2): b_{24}+c_{126}+c_{246}=0\), whose terms are now
\(a_3,0,0\). Every coordinate linked to \(a_3\) is therefore zero.
\item Equations \(E(6,7),E(7,4),E(7,6)\) reduce to
\[
 a_1+a_7=0,\qquad a_7+a_4=0,\qquad a_4=0.
\]
Thus \(a_7=a_4=a_1=0\). Finally \(E(6,4),E(6,6)\) give
\(c_{145}=a_6=0\).
\end{enumerate}
These relations account for all \(7+21+35=63\) coordinates and complete
the proof of the spanning assertion for every row of Table~\ref{two:table}.

{\raggedright

\noindent\emph{Locators.} Theorem, section, footnote, page and appendix
numbers cited in the text refer to the arXiv version listed (for example v3),
to the version at the URL given for \cite{OBrienGeneration}
and~\cite{PeyreHomogeneous}, and to the Itogi Nauki original for
\cite{OpolkaLifting}; for the other items they refer to the published
version.

\par}

\end{document}